\documentclass[11pt]{article}
\usepackage[a4paper,margin=1.05in]{geometry}
\usepackage{amsmath,amssymb,amsthm,mathtools}
\usepackage{microtype,enumitem,booktabs,cite,needspace}
\usepackage{authblk}
\usepackage{type1cm}
\usepackage[colorlinks=true,linkcolor=blue,filecolor=blue,urlcolor=blue,citecolor=cyan]{hyperref}
\newtheorem{theorem}{Theorem}[section]
\newtheorem{lemma}[theorem]{Lemma}
\newtheorem{proposition}[theorem]{Proposition}
\newtheorem{corollary}[theorem]{Corollary}
\newtheorem{conjecture}[theorem]{Conjecture}
\numberwithin{equation}{section}
\newtheorem{claim}{Claim}[section]
\newcommand{\nt}{\mathrm{nt}}
\newcommand{\tr}{\mathrm{tr}}
\allowdisplaybreaks
\begin{document}
\title{Extremal and typical structure of intersecting families of permutations}
\author[1]{Zixu Li\thanks{Email: 652025210010@smail.nju.edu.cn}}
\author[1]{Jiabao Yang\thanks{Email: jbyang1215@nju.edu.cn}}
\author[2]{Leilei Zhang\thanks{Email: leilei-zhang-gt@outlook.com}}
	
\affil[1]{\small School of Mathematics, Nanjing University, Nanjing, P.R. China}
\affil[2]{\small Faculty of Environment and Information Sciences, Yokohama National University, Yokohama, Japan}
\date{}
\maketitle
\begin{abstract}
A family of permutations in the symmetric group $S_n$ is $t$-intersecting if any two members agree on at least $t$ indices, and is trivial if all members agree on the same $t$ indices.
Two families $\mathcal{A},\mathcal{B}\subseteq S_n$ are $t$-cross-intersecting if every member of $\mathcal{A}$ agrees with every member of $\mathcal{B}$ on at least $t$ indices.
Ellis, Friedgut and Pilpel (JAMS, 2011) proved that such families satisfy the product bound $|\mathcal{A}||\mathcal{B}|\le((n-t)!)^2$ for sufficiently large $n$ depending on $t$.
Later, Keller, Lifshitz, Minzer and Sheinfeld (Adv. Math., 2024) established this bound for $n\ge Ct$, where $C$ is an absolute constant, and Wen and Lv showed that one may take $C=400$.
In this paper, we first prove that the product bound holds for $n>2t+800$ and characterize all pairs of families attaining equality.
The coefficient $2$ is best possible.
Using the stability theorem of Keller, Kupavskii, Lifshitz and Sheinfeld and the counting method of Balogh, Das, Delcourt, Liu and Sharifzadeh (JCTA, 2015), we prove that, for every integer sequence $t=t(n)$ satisfying $1\le t\le(n-1)/2$, almost all $t$-intersecting families are trivial as $n\to\infty$, and their total number is $\bigl(\binom nt^2t!+o(1)\bigr)2^{(n-t)!}$.
This extends the result of Balogh, Das, Delcourt, Liu and Sharifzadeh from fixed $t$ and sufficiently large $n$ to the sharp range $n\ge2t+1$.
In addition, we also extend some earlier results.
\end{abstract}

\section{Introduction}\label{sec:introduction}
\subsection{Background}
For a positive integer $n$, let $[n]=\{1,\ldots,n\}$ and let $S_n$ be the symmetric group on $[n]$.
We regard each permutation $\sigma$ as the set $\{(i,\sigma(i)):i\in[n]\}$.
Two permutations $\sigma,\tau\in S_n$ agree on an index $i$ if $\sigma(i)=\tau(i)$, so $|\sigma\cap\tau|=|\{i\in[n]:\sigma(i)=\tau(i)\}|$.
For an integer $1\le t\le n$, two families $\mathcal{A},\mathcal{B}\subseteq S_n$ are \emph{$t$-cross-intersecting} if $|\sigma\cap\tau|\ge t$ for every $\sigma\in\mathcal{A}$ and $\tau\in\mathcal{B}$.
A family $\mathcal{F}\subseteq S_n$ is \emph{$t$-intersecting} if any two permutations in $\mathcal{F}$ agree on at least $t$ indices.

A \emph{partial permutation} is an injective function from a subset of $[n]$ to $[n]$. 
Equivalently, it is a set obtained from some permutation $\sigma\in S_n$ by deleting zero or more pairs $(i,\sigma(i))$.
A family $\mathcal{C}\subseteq S_n$ is a \emph{$t$-coset} if $\mathcal{C}=\{\sigma\in S_n:R\subseteq\sigma\}$ for some partial permutation $R$ of size $t$.
Clearly, every $t$-coset has size $(n-t)!$.
A $t$-intersecting family $\mathcal{F}\subseteq S_n$ is \emph{trivial} if it is contained in a $t$-coset, and \emph{nontrivial} otherwise.
A $t$-cross-intersecting pair $(\mathcal{A},\mathcal{B})$ is \emph{trivial} if $\mathcal{A}\cup\mathcal{B}$ is trivial, and \emph{nontrivial} otherwise.

The extremal problem asks for the maximum size of a $t$-intersecting family, or the maximum product of the sizes of two $t$-cross-intersecting families.
One may also ask how many $t$-intersecting families there are and whether almost all of them are trivial.
For fixed $t$ and sufficiently large $n$, Ellis, Friedgut and Pilpel \cite{EFP} determined the extremal families, and Balogh, Das, Delcourt, Liu and Sharifzadeh \cite{BDDLS} proved that almost all $t$-intersecting families are trivial.
In this paper, we consider these questions when $t$ may grow with $n$, particularly when $n$ is close to $2t$.
We first recall the results on the maximum size of a $t$-intersecting family and the maximum product of the sizes of two $t$-cross-intersecting families, and then discuss the number of $t$-intersecting families in $S_n$ and the proportion of such families that are trivial.
Throughout the paper, $\log$ denotes the logarithm to base $2$, and $\ln$ denotes the natural logarithm.

\smallskip
Frankl and Deza \cite{FD} determined the maximum size of a 1-intersecting family of permutations.

\begin{theorem}[Frankl and Deza {\cite{FD}}]
\label{thm:FD}
Let $n\ge1$ be an integer.
If $\mathcal{A}\subseteq S_n$ is $1$-intersecting, then $|\mathcal{A}|\le(n-1)!$.
\end{theorem}

Cameron and Ku \cite{CK} and, independently, Larose and Malvenuto \cite{LM} proved that equality holds only for $1$-cosets.
For general $t$, Frankl and Deza \cite{FD} proposed the following conjecture.

\begin{conjecture}[Frankl and Deza {\cite{FD}}]
\label{conj:FD}
Let $t\ge1$ be an integer.
For sufficiently large $n$ depending on $t$, every $t$-intersecting family $\mathcal{A}\subseteq S_n$ satisfies $|\mathcal{A}|\le(n-t)!$.
\end{conjecture}

Ellis, Friedgut and Pilpel \cite{EFP} later proved this conjecture in 2011 and characterized the families attaining equality.

\begin{theorem}[Ellis, Friedgut and Pilpel {\cite{EFP}}]
\label{thm:EFP-single}
Let $t\ge1$ be an integer.
For sufficiently large $n$ depending on $t$, every $t$-intersecting family $\mathcal{A}\subseteq S_n$ satisfies $|\mathcal{A}|\le(n-t)!$.
Equality holds if and only if $\mathcal{A}$ is a $t$-coset.
\end{theorem}

Ellis, Friedgut and Pilpel also proved the following product bound for two $t$-cross-intersecting families.
Their proof uses eigenvalue techniques, together with the representation theory of $S_n$.

\begin{theorem}[Ellis, Friedgut and Pilpel {\cite{EFP}}]
\label{thm:EFP-cross}
Let $t\ge1$ be an integer.
For all sufficiently large $n$ depending on $t$, $t$-cross-intersecting families $\mathcal{A},\mathcal{B}\subseteq S_n$ satisfy $|\mathcal{A}||\mathcal{B}|\le((n-t)!)^2$.
Equality holds if and only if $\mathcal{A}=\mathcal{B}=\mathcal{C}$ for some $t$-coset $\mathcal{C}$.
\end{theorem}

For $t=2$ and $n\geq 2$, Meagher and Razafimahatratra \cite{MR} used a weighted version of Hoffman's bound to prove that every $2$-intersecting family in $S_n$ has size at most $(n-2)!$. Chase, Dafni, Filmus and Lindzey \cite{CDFL} later showed that equality holds only for $2$-cosets.
In 2024, Kupavskii and Zakharov \cite{KZ} introduced the spread approximation method, a purely combinatorial approach based on the work of Alweiss, Lovett, Wu and Zhang \cite{ALWZ} on the Erd\H{o}s--Rado sunflower conjecture. 
A key ingredient of this method is the notion of spreadness, which measures how evenly the members of a family are distributed among the sets containing a prescribed subset. 
Using this method, Kupavskii and Zakharov \cite{KZ} proved that every $t$-intersecting family in $S_n$ has size at most $(n-t)!$ whenever $n>2^{22}t\log^2 n$, substantially extending the range of $t$ covered by Theorem \ref{thm:EFP-single}. 
They also obtained the same bound for families in which no two permutations agree on exactly $t-1$ indices for a wider range of $t$ than that obtained by Ellis and Lifshitz \cite{EL}, whose proof relies on the junta method and the representation theory of the symmetric group.

Subsequently, Keller, Lifshitz, Minzer and Sheinfeld \cite{KLMS} removed the logarithmic factor in the condition on $n$ and extended the result to $t$-cross-intersecting families. Their proof combines hypercontractivity for global functions with an inductive argument and yields the following product bound and stability result.

\begin{theorem}[Keller, Lifshitz, Minzer and Sheinfeld {\cite{KLMS}}]
\label{thm:KLMS-product}
There exists an absolute constant $C\ge1$ such that the following holds for all integers $t\ge1$ and $n\ge Ct$.
If $\mathcal{A},\mathcal{B}\subseteq S_n$ are $t$-cross-intersecting, then $|\mathcal{A}||\mathcal{B}|\le((n-t)!)^2$.
Moreover, if $|\mathcal{A}||\mathcal{B}|\ge(3/4)((n-t)!)^2$, then $(\mathcal{A},\mathcal{B})$ is trivial.
\end{theorem}

For fixed $t$ and sufficiently large $n$, Ellis \cite{Ellis,EllisCK} determined the maximum size of a nontrivial $t$-intersecting family in $S_n$. Using the spread approximation method, Wen and Lv \cite{WL} extended this result to $n\ge 400t$ and obtained sharp product bounds for nontrivial $t$-cross-intersecting pairs in the same range.
Further progress on the maximum size of a single family was obtained in an earlier preprint of Kupavskii \cite{Kupavskii}, subsequently superseded by \cite{KKLS}, and in work of Saengrungkongka \cite{Saen}.
Keller, Kupavskii, Lifshitz and Sheinfeld \cite{KKLS} established a complete intersection theorem that determines the maximum size for every $1\le t\le n$ once $n$ exceeds an absolute constant.
For the related problem of forbidding one intersection size between two families, see Keller, Lifshitz and Sheinfeld \cite{KLS}.

\smallskip
We now turn to the number of $t$-intersecting families.
Let $I_t(n)$, $I_t^{\tr}(n)$ and $I_t^{\nt}(n)$ denote the numbers of all, trivial and nontrivial $t$-intersecting families in $S_n$, respectively.
Balogh, Das, Delcourt, Liu and Sharifzadeh \cite{BDDLS} proved the following counting theorem for fixed $t$.

\begin{theorem}[Balogh, Das, Delcourt, Liu and Sharifzadeh {\cite{BDDLS}}]\label{thm:BDDLS-permutation-count}
Let $t$ be a fixed positive integer.
As $n\to\infty$, almost all $t$-intersecting families of permutations in $S_n$ are trivial, and
\[
I_t(n)=\left(\binom nt^2t!+o(1)\right)2^{(n-t)!}.
\]
\end{theorem}

Balogh, Das, Delcourt, Liu and Sharifzadeh also proved two extensions in the sparse setting of Theorem \ref{thm:BDDLS-permutation-count}.
They first considered $t$-intersecting families of permutations of size $a$ and proved the following theorem.

\begin{theorem}[Balogh, Das, Delcourt, Liu and Sharifzadeh {\cite{BDDLS}}]\label{thm:BDDLS-permutation-size}
Let $t$ be a fixed positive integer, and let $a=a(n)$ be an integer satisfying $n2^{2n-2t+2}\log n\le a\le(n-t)!$.
As $n\to\infty$, almost all $t$-intersecting families of size $a$ in $S_n$ are trivial.
\end{theorem}

It is worth noting that each maximum trivial $t$-intersecting family has $\binom{(n-t)!}{a}$ subfamilies of size $a$.
For $p\in[0,1]$, let $(S_n)_p$ be the random subset of $S_n$ obtained by retaining each permutation independently with probability $p$.
An event occurs \emph{with high probability} if its probability tends to one as $n\to\infty$.
Balogh, Das, Delcourt, Liu and Sharifzadeh \cite{BDDLS} proved a second result: the following random version of Theorem \ref{thm:EFP-single}.

\begin{theorem}[Balogh, Das, Delcourt, Liu and Sharifzadeh {\cite{BDDLS}}]\label{thm:BDDLS-permutation-random}
Let $t$ be a fixed positive integer, and let $p=p(n)\in[0,1]$ satisfy $p\ge800n2^{2n-2t}\log n/(n-t)!$.
Then, with high probability, every largest $t$-intersecting subfamily of $(S_n)_p$ is trivial.
\end{theorem}

\subsection{Our results}
\subsubsection{Extremal and stability}
Our first result extends the product bound for two $t$-cross-intersecting families of permutations to the range $n>2t+800$. 
The coefficient $2$ cannot be replaced by a smaller constant, even if the additive constant is increased.

\begin{theorem}\label{thm:cross-product}
Let $t\ge1$ and $n>2t+800$ be integers.
If $\mathcal{A},\mathcal{B}\subseteq S_n$ are $t$-cross-intersecting, then
\[
|\mathcal{A}||\mathcal{B}|\le((n-t)!)^2.
\]
Equality holds if and only if $\mathcal{A}=\mathcal{B}=\mathcal{C}$ for some $t$-coset $\mathcal{C}$.
\end{theorem}

We also prove a stability result for two $t$-cross-intersecting families of permutations when the product of their sizes is at least $23/25$ of $((n-t)!)^2$.
For this threshold, the coefficient $48/23$ below is best possible.

\begin{theorem}\label{thm:cross-stability}
Let $t\ge1$ and $n>(48/23)t+800$ be integers.
If $\mathcal{A},\mathcal{B}\subseteq S_n$ are $t$-cross-intersecting and $|\mathcal{A}||\mathcal{B}|\ge(23/25)((n-t)!)^2$, then $(\mathcal{A},\mathcal{B})$ is trivial.
\end{theorem}

Taking $\mathcal{B}=\mathcal{A}$ yields the following bounds for a single family.

\begin{corollary}\label{cor:single-explicit}
Let $t\ge1$ and $n>2t+800$ be integers, and let $\mathcal{A}\subseteq S_n$ be $t$-intersecting.
Then $|\mathcal{A}|\le(n-t)!$.
Equality holds if and only if $\mathcal{A}$ is a $t$-coset.
If also $n>(48/23)t+800$ and $|\mathcal{A}|\ge(\sqrt{23}/5)(n-t)!$, then $\mathcal{A}$ is trivial.
\end{corollary}

The following construction, also used in \cite{WL}, shows that the coefficients $2$ and $48/23$ are best possible.
Let $t\ge1$ and $n-t\ge3$, and choose $T\subseteq[n]$ of size $t+1$.
Let $\mathcal{A}$ consist of all permutations fixing every index in $T$, and let $\mathcal{B}$ consist of all permutations fixing at least $t$ indices in $T$.
These families are $t$-cross-intersecting.
Among the permutations in $\mathcal{B}$, those in $\mathcal{A}$ fix all $t+1$ points of $T$, while the others move exactly one point of $T$.
Hence
\[
|\mathcal{A}|=(n-t-1)!\quad \text{and}\quad
|\mathcal{B}|=(t+1)(n-t)!-t(n-t-1)!.
\]
Since $|\mathcal{B}|>(n-t)!$, the pair is nontrivial. Moreover,
\begin{equation*}
\frac{|\mathcal{A}||\mathcal{B}|}{((n-t)!)^2}
=\frac{t}{n-t}+\frac{n-2t}{(n-t)^2}
=1-\frac{(n-2t)(n-t-1)}{(n-t)^2}.
\end{equation*}
At $n=2t-1$ and $t\ge4$, this ratio exceeds one.
For the stability statement, take $t$ to be a positive multiple of $23$ and $n=48t/23$.
The ratio exceeds $23/25$, while the pair remains nontrivial.
Thus the coefficients $2$ and $48/23$ in Theorems \ref{thm:cross-product} and \ref{thm:cross-stability}, respectively, are best possible.

\subsubsection{Typical structure}
The next three theorems extend the counting and random results of Balogh, Das, Delcourt, Liu and Sharifzadeh \cite{BDDLS} to the range $n\ge 2t+1$.
They correspond to Theorems \ref{thm:BDDLS-permutation-count}, \ref{thm:BDDLS-permutation-size} and \ref{thm:BDDLS-permutation-random}, respectively.

\begin{theorem}\label{p:thm:trivial}
Let $t=t(n)$ be an integer satisfying $1\le t\le(n-1)/2$.
As $n\to\infty$, almost all $t$-intersecting families of permutations in $S_n$ are trivial, and
\[
I_t(n)=\left(\binom nt^2t!+o(1)\right)2^{(n-t)!}.
\]
\end{theorem}

The factor $\binom nt^2t!$ counts the distinct $t$-cosets in this range.
Each has $2^{(n-t)!}$ subfamilies, and the number of families contained in more than one $t$-coset is $o(2^{(n-t)!})$.

\begin{theorem}\label{p:thm:fixedsize}
Let $t=t(n)$ and $a=a(n)$ be integers satisfying $1\le t\le(n-1)/2$ and $n2^{2n-2t+2}\log n\le a\le(n-t)!$.
As $n\to\infty$, almost all $t$-intersecting families of size $a$ in $S_n$ are trivial.
\end{theorem}

\begin{theorem}\label{p:thm:random}
Let $t=t(n)$ be an integer satisfying $1\le t\le(n-1)/2$, and let $p=p(n)\in[0,1]$ satisfy $p\ge800n2^{2n-2t}\log n/(n-t)!$.
Then, with high probability, every largest $t$-intersecting subfamily of $(S_n)_p$ is trivial.
\end{theorem}

To describe the typical nontrivial families when $n$ is close to $2t$, we need the following construction.
The resulting count will also show that the range $n\ge2t+1$ in Theorem \ref{p:thm:trivial} is best possible.
For $n\ge t+2$ and a partial permutation $P$ of size $t+2$, define
\begin{equation}\label{p:eq:H}
\mathcal{H}(P)=\{\sigma\in S_n:|\sigma\cap P|\ge t+1\}.
\end{equation}
Any two members of $\mathcal{H}(P)$ contain at least $t$ common pairs of $P$, so $\mathcal{H}(P)$ is $t$-intersecting.
For convenience, we let
\[
L=(t+2)(n-t-1)!-(t+1)(n-t-2)!.
\]

\begin{theorem}\label{p:thm:nontrivial}
Let $t\ge2$ be an integer, let $q=q(t)$ be a nonnegative integer with $q=o(t)$, and let $n=2t+q$.
As $t\to\infty$, we have
\[
I_t^{\nt}(n)=\left(\binom{n}{t+2}^{2}(t+2)!+o(1)\right)2^L.
\]
Almost all nontrivial $t$-intersecting families are contained in a unique family $\mathcal{H}(P)$, where $P$ is a partial permutation of size $t+2$.
\end{theorem}

For all sufficiently large $t$, distinct partial permutations $P$ determine distinct families $\mathcal{H}(P)$, so $\binom{n}{t+2}^{2}(t+2)!$ counts these families without repetition.
Taking $q=0$ in Theorem \ref{p:thm:nontrivial}, we obtain, as $t\to\infty$,
\begin{align*}
I_t^{\nt}(2t)=\left(\binom{2t}{t+2}^{2}(t+2)!+o(1)\right)2^{t!+(t-3)(t-2)!}.
\end{align*}
On the other hand, every trivial $t$-intersecting family is contained in one of the $\binom{2t}{t}^{2}t!$ distinct $t$-cosets, each of which has size $t!$. Since $\log(\binom{2t}{t}^{2}t!)=O(t\log t)=o((t-3)(t-2)!)$, we have
\[
I_t^{\tr}(2t)\le\binom{2t}{t}^{2}t!\,2^{t!}=o(I_t^{\nt}(2t)).
\]
Thus almost all $t$-intersecting families are nontrivial at $n=2t$, and the range in Theorem \ref{p:thm:trivial} cannot be extended to $n\ge2t$.

\subsection{Proof outline}
For the product and stability theorems, if the product is sufficiently large, we first use bounds in smaller symmetric groups to find $t$ pairs with distinct first and second coordinates, each belonging to most members of both families.
These pairs determine a $t$-coset.
We then bound the number of members outside this coset by a concentration argument.
An estimate for permutations with no fixed points shows that, if either family has a member outside the coset, the product is too small.
This proves that both families lie in the coset. Induction on $t$ and $n$ gives the stated bounds on $n$.

For the typical structure results, we use the stability theorem of Keller, Kupavskii, Lifshitz and Sheinfeld \cite{KKLS}.
Together with estimates for the sizes of their extremal constructions, it shows that every nontrivial family is either contained in some $\mathcal{H}(P)$ or has size at most two thirds of $\max\{(n-t)!,L\}$ in the ranges considered here.
Following Balogh, Das, Delcourt, Liu and Sharifzadeh \cite{BDDLS}, we extend each nontrivial family to a maximal $t$-intersecting family and count subfamilies of these maximal families according to whether the latter are contained in some $\mathcal{H}(P)$.
We also bound the intersections of distinct $t$-cosets and of distinct families $\mathcal{H}(P)$ to estimate the number of subfamilies counted more than once.
For $n\ge2t+1$, the difference $(n-t)!-|\mathcal{H}(P)|$ is at least $(n-t-2)!$, while the logarithm of the number of maximal families is $o((n-t-2)!)$.
It follows that the number of nontrivial families is $o(2^{(n-t)!})$.
For families of prescribed size and random subfamilies, we treat the families contained in some $\mathcal{H}(P)$ separately from the smaller maximal families.
This proves the results throughout $n\ge2t+1$ under the same bounds on the family size and on $p$ as in Theorems \ref{thm:BDDLS-permutation-size} and \ref{thm:BDDLS-permutation-random}.


\section{Preliminaries}\label{sec:preliminaries}
For a partial permutation $X$ and a family $\mathcal{F}\subseteq S_n$, let $\mathcal{F}[X]=\{\sigma\in\mathcal{F}:X\subseteq\sigma\}$.
In particular, if $|X|=t$, then $S_n[X]$ is the $t$-coset determined by $X$.
For integers $0\le j\le v$, let $(v)_j=v!/(v-j)!$.
For $1\le s\le v$, let $\Phi(v,s)$ be the maximum of $|\mathcal{F}||\mathcal{G}|/((v-s)!)^2$ over all $s$-cross-intersecting families $\mathcal{F},\mathcal{G}\subseteq S_v$.
We take both families to be the same $s$-coset shows that $\Phi(v,s)\ge1$.
Let $d_j$ denote the number of permutations $\sigma\in S_j$ such that $\sigma(i)\ne i$ for every $i\in[j]$. Such permutations are called \emph{derangements}. By the inclusion-exclusion principle,
\[
d_j=\sum_{k=0}^{j}(-1)^k\binom jk(j-k)!
=j!\sum_{k=0}^{j}\frac{(-1)^k}{k!}.
\]
Since $1/(2k)!-1/(2k+1)!>0$ for every $k\ge2$, we have, for $j\ge3$, $d_j/j!\ge1/3$.

\begin{lemma}\label{lem:avoid}
Let $v\ge3$ and let $X$ be a partial permutation on $[v]$.
At least $v!/3$ permutations in $S_v$ contain no pair of $X$.
\end{lemma}
\begin{proof}
We extend $X$ to a permutation $\rho\in S_v$. Then it suffices to count the permutations that disagree with $\rho$ at every index. There are exactly $d_v$ such permutations, and $d_v\ge v!/3$.
\end{proof}

We derive the bound needed for $t=1$ from the following theorem of Wen and Lv on nontrivial $t$-cross-intersecting pairs.

\begin{theorem}[Wen and Lv {\cite{WL}}]\label{thm:WL}
Let $t\ge1$ and $n\ge400t$ be integers.
If $\mathcal{F},\mathcal{G}\subseteq S_n$ are $t$-cross-intersecting and the pair $(\mathcal{F},\mathcal{G})$ is nontrivial, then
\[
|\mathcal{F}||\mathcal{G}|
\le\bigl((n-t)!-d_{n-t}-d_{n-t-1}\bigr)\bigl((n-t)!+t\bigr).
\]
\end{theorem}

\begin{corollary}\label{cor:one}
For $n\ge400$, every $1$-cross-intersecting pair in $S_n$ has product at most $((n-1)!)^2$.
If the pair is nontrivial, its product is less than $0.68((n-1)!)^2$.
\end{corollary}
\begin{proof}
For a trivial pair, each family has at most $(n-1)!$ members.
For a nontrivial pair, Theorem \ref{thm:WL} and the derangement bound imply
\[
\frac{|\mathcal{F}||\mathcal{G}|}{((n-1)!)^2}
\le\left(1-\frac{d_{n-1}+d_{n-2}}{(n-1)!}\right)
\left(1+\frac1{(n-1)!}\right)
\le\frac23\left(1+\frac1{(n-1)!}\right)<0.68,
\]
as desired.
\end{proof}

We use the following lemma in the proof of Lemma~\ref{lem:dense} to obtain the probability bound in Claim~\ref{claim:dense-concentration}.

\begin{lemma}[Hoeffding {\cite{Hoeffding}}]\label{lem:hoeffding}
If a real random variable $Z$ satisfies $\mathbb{E}Z=0$ and $a\le Z\le b$ almost surely, then $\mathbb{E}e^{\lambda Z}\le\exp(\lambda^2(b-a)^2/8)$ for every real $\lambda$.
\end{lemma}

For integers $1\le t\le n$ and $0\le r\le\lfloor(n-t)/2\rfloor$, define
\[
\mathcal{A}_r=\{\sigma\in S_n:|\{i\in[t+2r]:\sigma(i)=i\}|\ge t+r\}.
\]
Note that each $\mathcal{A}_r$ is $t$-intersecting.
For $\mathcal{F}\subseteq S_n$ and $\alpha,\beta\in S_n$, the family $\alpha\mathcal{F}\beta=\{\alpha\sigma\beta:\sigma\in\mathcal{F}\}$ is a \emph{double translate} of $\mathcal{F}$.
Clearly, $|\alpha\mathcal{F}\beta|=|\mathcal{F}|$ and $|\alpha\sigma\beta\cap\alpha\tau\beta|=|\sigma\cap\tau|$ for all $\sigma,\tau\in\mathcal{F}$. In particular, every double translate of a $t$-intersecting family is also $t$-intersecting.
The double translates of $\mathcal{A}_0$ are the $t$-cosets.
When $n\ge t+2$, the double translates of $\mathcal{A}_1$ are the families $\mathcal{H}(P)$ in \eqref{p:eq:H}.

\begin{theorem}[Keller, Kupavskii, Lifshitz and Sheinfeld {\cite{KKLS}}]\label{p:thm:stability}
For every $\eta>0$, there exists $n_1(\eta)$ such that the following holds whenever $n>n_1(\eta)$ and $1\le t\le n$.
If a $t$-intersecting family $\mathcal{F}\subseteq S_n$ satisfies
\[
|\mathcal{F}|\ge(1-e^{-1}+\eta)\max_{0\le r\le\lfloor(n-t)/2\rfloor}|\mathcal{A}_r|,
\]
then $\mathcal{F}$ is contained in a double translate of some $\mathcal{A}_r$.
\end{theorem}

A $t$-intersecting family is maximal if it has no proper $t$-intersecting extension in $S_n$.
Let $M_t(n)$ denote the number of maximal $t$-intersecting families.

\begin{proposition}[Balogh, Das, Delcourt, Liu and Sharifzadeh {\cite{BDDLS}}]\label{p:prop:maximal}
For $n\ge2$ and $1\le t<n$,
\[
M_t(n)\le n^{\,n2^{2n-2t+1}}.
\]
\end{proposition}

This bound holds for every $1\le t<n$, including when $t$ grows with $n$.
To count subfamilies of several given families, we must also bound the number counted more than once. The next lemma states the bound obtained in the proof of Lemma 2.4 of \cite{BDDLS}.

\begin{lemma}[Balogh, Das, Delcourt, Liu and Sharifzadeh {\cite{BDDLS}}]\label{gen:overlap}
Suppose that $\mathcal{C}_1,\ldots,\mathcal{C}_B$ are distinct families, each of size $N_0$, and that $|\mathcal{C}_i\cap\mathcal{C}_j|\le N_2$ for $i\ne j$.
The number of distinct families contained in at least one of them lies between $B2^{N_0}-\binom B2 2^{N_2}$ and $B2^{N_0}$.
If $2\log B+N_2-N_0\to-\infty$, this number is $(B+o(1))2^{N_0}$, and only $o(2^{N_0})$ families lie in two or more of them.
\end{lemma}
\begin{proof}
For completeness, we include a short proof.
Counting the subfamilies of each $\mathcal{C}_i$ separately gives the upper bound $B2^{N_0}$.
For $i<j$, exactly $2^{|\mathcal{C}_i\cap\mathcal{C}_j|}$ subfamilies are contained in both $\mathcal{C}_i$ and $\mathcal{C}_j$.
Subtracting the sum of these numbers gives a lower bound: a subfamily contained in exactly $k$ of the given families is then counted $k-\binom k2\le1$ times.
Since $|\mathcal{C}_i\cap\mathcal{C}_j|\le N_2$, the sum subtracted is at most $\binom B2 2^{N_2}$.
This also bounds the number of subfamilies contained in two or more of the given families.
Under the limiting assumption, $\binom B2 2^{N_2}=o(2^{N_0})$, the remaining statements follow.
\end{proof}

\begin{theorem}[Chernoff \cite{JLR}]\label{gen:chernoff}
Let $v$ be a nonnegative integer, let $p\in[0,1]$, and let $W\sim\operatorname{Bin}(v,p)$ have mean $\mu=vp$.
For $0<\varepsilon<1$, we have
\[
\mathbb{P}(W\ge(1+\varepsilon)\mu)\le e^{-\varepsilon^2\mu/3}\quad  \text{and} \quad
\mathbb{P}(W\le(1-\varepsilon)\mu)\le e^{-\varepsilon^2\mu/2}.
\]
\end{theorem}

\section{Proofs of the product and stability theorems}\label{sec:cross-proofs}
We first establish conditions under which both families lie in a common $t$-coset and derive bounds on $\Phi(v,s)$ for the induction. We then use these estimates to prove Theorems~\ref{thm:cross-product} and~\ref{thm:cross-stability}.

\subsection{Structural and inductive estimates}\label{sec:cosets}
The following lemma quantifies the observation that for two $t$-cross-intersecting families of permutations, the size of either family restricts the size of the other.

\begin{lemma}\label{lem:dense}
Let $m\ge800$ and $1\le d\le m$ be integers, and let $\mathcal{U},\mathcal{V}\subseteq S_m$ be $d$-cross-intersecting. If $|\mathcal{U}|/m!\ge200/m$, then $|\mathcal{V}|/m!<m^{-(3d+5)}$.
\end{lemma}

\begin{proof}
Suppose, for a contradiction, that $|\mathcal{V}|/m!\ge m^{-(3d+5)}$. Let $\kappa=m^{4/5}$. Choose a partial permutation $S$ of maximum size subject to $|\mathcal{V}[S]|\ge|\mathcal{V}|\kappa^{-|S|}$, and write $s=|S|$. Such a choice exists because the empty partial permutation satisfies this inequality.

\Needspace{6\baselineskip}
\begin{claim}\label{claim:dense-restriction}
$s\le20(3d+5)$.
\end{claim}
\begin{proof}[Proof of Claim \ref{claim:dense-restriction}]
Since at most $(m-s)!$ permutations contain $S$, we have
$m!m^{-(3d+5)}\kappa^{-s}\le|\mathcal{V}[S]|\le(m-s)!$, and hence
$m!/(m-s)!\le m^{3d+5}\kappa^s$. For $s>0$, the geometric mean of the $s$ largest factors of $m!$ is at least $(m!)^{1/m}\ge m/e$, where the inequality follows from $\ln(m!)\ge\int_1^m\ln x\,dx=m\ln m-m+1$. The product of these $s$ factors is $m!/(m-s)!$, so $(m/e)^s\le m^{3d+5}\kappa^s$. Taking natural logarithms gives
$s\ln(m/(e\kappa))\le(3d+5)\ln m$. 
Since $\kappa=m^{4/5}$ and $\ln m\ge\ln800>20/3$, we get $\ln(m/(e\kappa))=(\ln m)/5-1\ge(\ln m)/20$. Consequently, $s\le20(3d+5)$, which also holds when $s=0$.
\end{proof}

\Needspace{6\baselineskip}
\begin{claim}\label{claim:pair-frequency}
Each pair $(i,j)\notin S$ belongs to at most $|\mathcal{V}[S]|/\kappa$ members of $\mathcal{V}[S]$.
\end{claim}
\begin{proof}[Proof of Claim \ref{claim:pair-frequency}]
Fix $(i,j)\notin S$. If $S\cup\{(i,j)\}$ is not a partial permutation, then no member of $\mathcal{V}[S]$ contains $(i,j)$. Otherwise, the maximality of $s$ implies
$|\mathcal{V}[S\cup\{(i,j)\}]|<|\mathcal{V}|\kappa^{-(s+1)}\le|\mathcal{V}[S]|/\kappa$.
\end{proof}

We now choose $\pi$ uniformly from $S_m$. 
To bound $|\mathcal{U}|/m!$, we distinguish whether $\pi$ contains at least $d$ pairs of $S$. 
Thus
\[
\frac{|\mathcal{U}|}{m!}
=\mathbb{P}(\pi\in\mathcal{U},\ |\pi\cap S|\ge d)
 +\mathbb{P}(\pi\in\mathcal{U},\ |\pi\cap S|<d).
\]

For the first term, each pair of $S$ belongs to $\pi$ with probability $1/m$, so $\mathbb E|\pi\cap S|=s/m$. Markov's inequality and Claim \ref{claim:dense-restriction} then give
\[
\mathbb{P}(\pi\in\mathcal{U},\ |\pi\cap S|\ge d)
\le\mathbb{P}(|\pi\cap S|\ge d)
\le\frac{s}{md}
\le\frac{20(3d+5)}{md}
\le\frac{160}{m}.
\]

For the second term, let $g(\pi)$ be the proportion of members $\rho\in\mathcal{V}[S]$ such that $\pi\cap(\rho\setminus S)=\varnothing$. If $\pi\in\mathcal{U}$ and $|\pi\cap S|<d$, then every $\rho\in\mathcal{V}[S]$ must agree with $\pi$ on at least one pair outside $S$, since $|\pi\cap\rho|\ge d$. Hence the second term is at most $\mathbb{P}(g=0)$.

\Needspace{6\baselineskip}
\begin{claim}\label{claim:dense-concentration}
$\mathbb{P}(g=0)\le\exp(-m^{3/5}/18)<40/m$.
\end{claim}
\begin{proof}[Proof of Claim \ref{claim:dense-concentration}]

For each $\rho\in\mathcal{V}[S]$, since $\rho\setminus S$ is a partial permutation, Lemma~\ref{lem:avoid} gives $\mathbb{P}_\pi(\pi\cap(\rho\setminus S)=\varnothing)\ge1/3$. Averaging over $\rho\in\mathcal{V}[S]$ yields $\mathbb{E}_\pi g(\pi)\ge1/3$.

Reveal the images of $\pi$ in order, and let $Z_i=\mathbb E[g(\pi)\mid\pi(1),\ldots,\pi(i)]$, so that $Z_0=\mathbb Eg$ and $Z_m=g(\pi)$. Fix the first $i-1$ images. We show that the possible values of $Z_i$ differ by at most $2/\kappa$.

For two distinct choices of $\pi(i)$, interchanging the two images gives a bijection between the two sets of completions, where a completion is any permutation extending the prescribed partial permutation. If a member $\rho\in\mathcal{V}[S]$ is counted by $g$ before this interchange but not after it, then $\rho\setminus S$ contains one of the two new pairs of $\pi$. 
By Claim \ref{claim:pair-frequency}, each such pair outside $S$ belongs to at most $|\mathcal{V}[S]|/\kappa$ members of $\mathcal{V}[S]$. Reversing the interchange gives the same bound for members counted only after it. 
Thus the two values of $g$ differ by at most $2/\kappa$. Averaging over the paired completions shows that the values of $Z_i$ for the two choices of $\pi(i)$ differ by at most $2/\kappa$.

Each available choice of $\pi(i)$ has $(m-i)!$ completions, so $Z_{i-1}$ is the average of these conditional means. Given the first $i-1$ images, $Z_i-Z_{i-1}$ averages to zero over the available choices for $\pi(i)$ and ranges over an interval of length at most $2/\kappa$. For $\lambda>0$, applying Lemma~\ref{lem:hoeffding} to $Z_i-Z_{i-1}$ with parameter $-\lambda$ and multiplying by $e^{-\lambda Z_{i-1}}$, which is fixed under the conditioning, gives
\[
\mathbb E[e^{-\lambda Z_i}\mid\pi(1),\ldots,\pi(i-1)]\le e^{-\lambda Z_{i-1}}e^{\lambda^2/(2\kappa^2)}.
\]
Taking expectations over the first $i-1$ images gives $\mathbb E e^{-\lambda Z_i}\le e^{\lambda^2/(2\kappa^2)}\mathbb E e^{-\lambda Z_{i-1}}$. Iterating this inequality for $i=1,\ldots,m$ and using $Z_0=\mathbb Eg$ and $Z_m=g$, we obtain $\mathbb E e^{-\lambda g}\le e^{-\lambda\mathbb Eg+m\lambda^2/(2\kappa^2)}$. Since $e^{-\lambda g}=1$ whenever $g=0$ and $\mathbb Eg\ge1/3$, taking $\lambda=\kappa^2/(3m)$ and using that $x e^{-x^{3/5}/18}$ decreases for $x\ge800$ gives
\[
\mathbb{P}(g=0)\le\mathbb E e^{-\lambda g}\le e^{-\kappa^2/(18m)}=e^{-m^{3/5}/18}\le\frac{800e^{-800^{3/5}/18}}{m}<\frac{800e^{-3}}{m}<\frac{40}{m},
\]
as desired.
\end{proof}

Combining the two probability bounds, we obtain
\[
\frac{|\mathcal{U}|}{m!}\le\mathbb{P}(|\pi\cap S|\ge d)+\mathbb{P}(g=0)<\frac{160}{m}+\frac{40}{m}=\frac{200}{m},
\]
a contradiction.
\end{proof}

We use Lemma \ref{lem:dense} to bound the number of members outside a $t$-coset when that coset contains sufficiently many members of the other family.

\begin{lemma}\label{lem:tail}
Let $m=n-t\ge3$, let $\mathcal{A},\mathcal{B}\subseteq S_n$ be $t$-cross-intersecting, and let $\mathcal{C}$ be a $t$-coset. If $\mathcal{B}\setminus\mathcal{C}\ne\varnothing$, then $|\mathcal{A}\cap\mathcal{C}|\le 2m!/3$. If $m\ge\max\{800,t\}$ and $|\mathcal{A}\cap\mathcal{C}|\ge 200(m-1)!$, then $|\mathcal{B}\setminus\mathcal{C}|<m!/m^2$.
\end{lemma}

\begin{proof}
Relabel the images so that $\mathcal{C}$ consists of the permutations fixing every point of a set $T$ of size $t$. Let $O=[n]\setminus T$ and $\mathcal{U}=\{\sigma|_O:\sigma\in\mathcal{A}\cap\mathcal{C}\}$. Then $|\mathcal{U}|=|\mathcal{A}\cap\mathcal{C}|$.

For the first statement, suppose $\mathcal{B}\setminus\mathcal{C}\ne\varnothing$, and fix $\tau\in\mathcal{B}\setminus\mathcal{C}$. Let $D=\{i\in T:\tau(i)\ne i\}$ and $d=|D|\ge1$. Each $\sigma\in\mathcal{A}\cap\mathcal{C}$ agrees with $\tau$ at exactly $t-d$ points of $T$ and hence at at least $d$ points of $O$. At each such index $i\in O$, we have $\tau(i)=\sigma(i)\in O$. Hence every member of $\mathcal{U}$ contains at least one pair of the partial permutation $\tau\cap(O\times O)$. By Lemma~\ref{lem:avoid}, at least $m!/3$ permutations of $O$ avoid all its pairs and therefore lie outside $\mathcal{U}$, giving $|\mathcal{U}|\le 2m!/3$.

For the second statement, suppose $m\ge\max\{800,t\}$ and $|\mathcal{U}|\ge200(m-1)!$. We count the members of $\mathcal{B}\setminus\mathcal{C}$ according to the set of points they move in $T$. Fix a nonempty $D\subseteq T$, let $d=|D|$, and consider the permutations $\tau\in\mathcal{B}$ that move precisely the points of $D$ in $T$. Each such $\tau$ permutes $O\cup D$.

Every permutation can be written as a product of disjoint cycles. In the cycle decomposition of $\tau$ on $O\cup D$, delete the points of $D$ from each cycle, retaining the remaining points in their original cyclic order. Denote the resulting permutation of $O$ by $\bar\tau$, and let $\mathcal{V}_D$ be the family of all such $\bar\tau$. If $i,\tau(i)\in O$, then $\bar\tau(i)=\tau(i)$. Thus $\sigma|_O$ and $\bar\tau$ agree at the same $d$ or more points of $O$ where $\sigma$ and $\tau$ agree. Hence $\mathcal{U}$ and $\mathcal{V}_D$ are $d$-cross-intersecting. Since $|\mathcal{U}|/m!\ge200/m$, Lemma~\ref{lem:dense} gives $|\mathcal{V}_D|<m!m^{-(3d+5)}$.

To recover $\tau$ from $\bar\tau$, reinsert the $d$ points of $D$ in a fixed order. Each point can form a singleton cycle or follow one of at most $m+d-1$ existing points, so $\bar\tau$ has at most $(m+d)^d\le(2m)^d$ preimages. Summing over $D$ and using $\binom{t}{d}\le m^d$, we obtain
\[
|\mathcal{B}\setminus\mathcal{C}|\le\sum_{d=1}^t\binom{t}{d}(2m)^d m!\,m^{-(3d+5)}\le\frac{m!}{m^5}\sum_{d\ge1}(2/m)^d=\frac{2m!}{m^5(m-2)}<\frac{m!}{m^2}.\qedhere
\]
\end{proof}

We next use product bounds in $S_{n-1}$ and $S_{n-2}$ to find a $t$-coset and bound the number of members of each family outside it. Lemma \ref{lem:tail} then gives the following conditions under which both families are contained in that coset.

\begin{samepage}
\begin{lemma}\label{lem:structure}
Let $t\ge1$ and $m=n-t\ge\max\{399,t\}$ be integers. Suppose that $\Phi(n-1,t)\le G\le1.32$ and $\Phi(n-2,t)\le H$. Let $\omega=3/m$ and
\begin{equation}\label{eq:K}
K=\frac{Gt}{m(1-\omega)}+\frac{Ht(t-1)(n-1)}{(1-2\omega)m^2(m-1)^2}.
\end{equation}
Let $23/25\le \theta\le1$. If $\mathcal{A},\mathcal{B}\subseteq S_n$ are $t$-cross-intersecting and $|\mathcal{A}||\mathcal{B}|\ge \theta(m!)^2$, then a common $t$-coset contains both families whenever \textup{(i)} $\theta-K>2/3$ or \textup{(ii)} $m\ge800$ and $m(\theta-K)\ge201$.
\end{lemma}
\end{samepage}

\begin{proof}
We define $\beta=|\mathcal{A}||\mathcal{B}|/(m!)^2$. 
So $\beta\ge \theta\ge23/25$. 
Choose $\sigma\in\mathcal{A}$ and $\tau\in\mathcal{B}$ uniformly and independently. Consider the $n\times n$ matrices $(a_{ij})$ and $(b_{ij})$, where $a_{ij}=\mathbb{P}(\sigma(i)=j)$ and $b_{ij}=\mathbb{P}(\tau(i)=j)$. Each row and column of both matrices sums to one, since every index has exactly one image and every value has exactly one preimage under a permutation.

Fix an index $i$ and distinct images $j,\ell$. Consider all $\sigma\in\mathcal{A}$ with $\sigma(i)=j$ and all $\tau\in\mathcal{B}$ with $\tau(i)=\ell$. Delete $(i,j)$ from each such $\sigma$ and $(i,\ell)$ from each such $\tau$, then relabel $j$ as $\ell$ in the remaining images of $\tau$. Every agreement is preserved, since $\sigma$ and $\tau$ disagree at $i$ and $\sigma$ takes the value $j$ only at $i$. The resulting maps have common domain $[n]\setminus\{i\}$ and common image set $[n]\setminus\{j\}$. Relabelling the domain and images by $[n-1]$ yields two $t$-cross-intersecting families in $S_{n-1}$ of sizes $a_{ij}|\mathcal{A}|$ and $b_{i\ell}|\mathcal{B}|$, respectively.
The bound $\Phi(n-1,t)\le G$ therefore gives
\begin{equation}\label{eq:mixed}
a_{ij}b_{i\ell}\le\varepsilon:=\frac{G}{\beta m^2}\quad \text{for } j\ne\ell.
\end{equation}

Fix an index $i$ and an image $j$. Sum \eqref{eq:mixed} over the $n-1$ choices of $\ell\in[n]\setminus\{j\}$. Since the $i$th row of $(b_{ij})$ sums to one, we obtain
\[
a_{ij}(1-b_{ij})=\sum_{\ell\ne j}a_{ij}b_{i\ell}\le(n-1)\varepsilon.
\]
By symmetry, $b_{ij}(1-a_{ij})\le(n-1)\varepsilon$ as well. Since $m\sqrt\varepsilon\le\sqrt{G/\beta}\leq \sqrt{1.32/(23/25)}<6/5$ and $n\le2m$, we have $(n-1)\varepsilon<72/(25m)<\omega(1-\omega)$ for $m\ge399$.

By symmetry, assume $a_{ij}\ge b_{ij}$. Then $a_{ij}(1-a_{ij})\le a_{ij}(1-b_{ij})<\omega(1-\omega)$, so $a_{ij}<\omega$ or $a_{ij}>1-\omega$. In the first case $b_{ij}\le a_{ij}<\omega$. In the second, $1-b_{ij}<\omega(1-\omega)/a_{ij}<\omega$, so $b_{ij}>1-\omega$ as well. Let $X$ consist of all pairs $(i,j)$ for which both $a_{ij}$ and $b_{ij}$ exceed $1-\omega$. Since each row and column of $(a_{ij})$ sums to one, each contains at most one entry exceeding $1-\omega>1/2$. Thus $X$ is a partial permutation.

\Needspace{6\baselineskip}
\begin{claim}\label{claim:large-pairs}
$|X|\ge t$.
\end{claim}
\begin{proof}[Proof of Claim \ref{claim:large-pairs}]
Write $x=|X|$ and let $Y=|(\sigma\cap\tau)\setminus X|$. If $(i,j)\in X$, index $i$ contributes to $Y$ exactly when $\sigma(i)=\tau(i)\ne j$. By independence, the probability of this event is at most $(1-a_{ij})(1-b_{ij})<\omega^2$.

For each $i$ outside the domain of $X$, the probability of agreement at $i$ is $\sum_\ell a_{i\ell}b_{i\ell}$. Choose $j$ with $a_{ij}=a_*:=\max_\ell a_{i\ell}>0$. For $\ell\ne j$, we have $a_{i\ell}\le a_*$ and, by \eqref{eq:mixed}, $b_{i\ell}\le\varepsilon/a_*$. Since row $i$ of each matrix sums to one, $\sum_{\ell\ne j}a_{i\ell}b_{i\ell}\le\min\{a_*,\varepsilon/a_*\}\le\sqrt\varepsilon$. Since $(i,j)\notin X$, both $a_{ij}$ and $b_{ij}$ are less than $\omega$. Summing over all indices, we obtain
\[
\begin{aligned}
\mathbb{E}Y
=\sum_{(i,j)\in X}\sum_{\ell\ne j}a_{i\ell}b_{i\ell}+\sum_{i\notin\operatorname{dom}(X)}\sum_{\ell}a_{i\ell}b_{i\ell} \le x\omega^2+(n-x)(\omega^2+\sqrt{\varepsilon}) =n\omega^2+(n-x)\sqrt{\varepsilon}.
\end{aligned}
\]

Now suppose $x<t$, and let $E$ be the event that at least one of $\sigma,\tau$ misses a pair of $X$. At most $x$ agreements lie in $X$, and at least one fewer on $E$. Since there are at least $t$ agreements in total, $\mathbb EY\ge t-x+\mathbb{P}(E)$. Combining the two bounds and using $n=m+t$ yields
\[
(t-x-1)(1-\sqrt\varepsilon)+\mathbb{P}(E)\le(m+1)\sqrt\varepsilon+n\omega^2-1<\frac15+\frac{96}{5m}<\frac14.
\]
Here we used $m\sqrt\varepsilon<6/5$, $n\le2m$ and $m\ge399$. Since $1-\sqrt\varepsilon>1/4$, the nonnegative integer $t-x-1$ is zero and $\mathbb{P}(E)<1/4$.

Thus $x=t-1$, and by independence $|\mathcal{A}[X]||\mathcal{B}[X]|>(3/4)|\mathcal{A}||\mathcal{B}|$. Let $\mathcal{A}'$ and $\mathcal{B}'$ be obtained from $\mathcal{A}[X]$ and $\mathcal{B}[X]$, respectively, by deleting $X$ from each permutation and relabelling the remaining indices and images in the same way for both families. This preserves the size of each family and removes exactly $t-1$ agreements between any two permutations, one from each family. Thus $\mathcal{A}'$ and $\mathcal{B}'$ are $1$-cross-intersecting in $S_{m+1}$, with
\[
\frac{|\mathcal{A}'||\mathcal{B}'|}{(m!)^2}=\frac{|\mathcal{A}[X]||\mathcal{B}[X]|}{(m!)^2}>\frac{3}{4}\beta\ge\frac{3}{4}\cdot\frac{23}{25}=0.69>0.68.
\]
Since $m+1\ge400$, Corollary~\ref{cor:one} implies that $\mathcal{A}'$ and $\mathcal{B}'$ lie in a common $1$-coset. Undoing the relabelling, we obtain a pair $(i,j)\notin X$ shared by every permutation in $\mathcal{A}[X]\cup\mathcal{B}[X]$. Since $(i,j)$ is shared by every member of $\mathcal{A}[X]\cup\mathcal{B}[X]$, we have $\min\{a_{ij},b_{ij}\}\ge |\mathcal{A}[X]||\mathcal{B}[X]|/(|\mathcal{A}||\mathcal{B}|)>3/4$, contradicting $a_{ij},b_{ij}<\omega$ for $(i,j)\notin X$. Hence $|X|\ge t$.
\end{proof}

Choose $t$ pairs of $X$. Relabel them as $(i,i)$ for $i\in[t]$, and let $\mathcal{C}$ be the coset they determine.
\Needspace{6\baselineskip}
\begin{claim}\label{claim:coset-proportions}
For $\mathcal{F}\in\{\mathcal{A},\mathcal{B}\}$, we have $|\mathcal{F}\setminus\mathcal{C}|/|\mathcal{F}|\le K/\beta$.
\end{claim}
\begin{proof}[Proof of Claim \ref{claim:coset-proportions}]
By symmetry, it suffices to prove that $\mathbb{P}(\tau\notin\mathcal{C})\le K/\beta$ for a uniformly random $\tau\in\mathcal{B}$. If $\tau\notin\mathcal{C}$, then $\tau(i)=j\ne i$ for some $i\le t$. 
We distinguish two cases according to the value of $j$.

\smallskip
\noindent\textit{Case 1.} $j>t$.
Then \eqref{eq:mixed} gives $a_{ii}b_{ij}\le G/(\beta m^2)$. Since $a_{ii}>1-\omega$, we have $b_{ij}\le G/[\beta m^2(1-\omega)]$. There are $t(n-t)=tm$ choices for $(i,j)$ in this case.

\smallskip
\noindent\textit{Case 2.} $j\le t$.
We fix the value $\ell=\tau(j)$. Since $i\ne j$ and $\tau(i)=j$, we have $\ell\ne j$. Consider all $\sigma\in\mathcal{A}$ that fix both $i$ and $j$ and all $\tau\in\mathcal{B}$ with $\tau(i)=j$ and $\tau(j)=\ell$. Since $a_{ii},a_{jj}>1-\omega$, fewer than $\omega|\mathcal{A}|$ members of $\mathcal{A}$ move $i$, and the same holds for $j$. Thus at least $(1-2\omega)|\mathcal{A}|$ members of $\mathcal{A}$ fix both points. The number of such $\tau$ is $\mathbb{P}(\tau(i)=j,\tau(j)=\ell)|\mathcal{B}|$.

Every such $\sigma$ and $\tau$ disagree at both $i$ and $j$. Delete $(i,i)$ and $(j,j)$ from each such $\sigma$, and $(i,j)$ and $(j,\ell)$ from each such $\tau$. If $\ell\ne i$, replace the remaining image $i$ by $\ell$ in each $\tau$. This preserves every agreement, since $i$ is no longer an image of any $\sigma$. The resulting maps all have domain and image set $[n]\setminus\{i,j\}$. Relabelling the remaining points by $[n-2]$ therefore yields two $t$-cross-intersecting families in $S_{n-2}$.

Since these operations are reversible, the sizes of the resulting families equal the numbers of $\sigma$ and $\tau$ counted above. By $\Phi(n-2,t)\le H$, the product of these sizes is at most $H((m-2)!)^2$. Hence
\[
\mathbb{P}(\tau(i)=j,\tau(j)=\ell)\le\frac{H((m-2)!)^2}{(1-2\omega)|\mathcal{A}||\mathcal{B}|}=\frac{H}{\beta(1-2\omega)m^2(m-1)^2}.
\]
There are $t(t-1)$ choices for $(i,j)$ and $n-1$ choices for $\ell\ne j$. 

Summing the bounds over both cases and using \eqref{eq:K}, we obtain $\mathbb{P}(\tau\notin\mathcal{C})\le K/\beta$.
\end{proof}

We now prove the two sufficient conditions. 
By symmetry, we assume that $|\mathcal{A}|\ge|\mathcal{B}|$. 
Under either condition, $\theta>K$. Since $|\mathcal{A}|/m!\ge\sqrt \beta\ge\sqrt \theta\ge \theta$, Claim \ref{claim:coset-proportions} gives
\[
\frac{|\mathcal{A}\cap\mathcal{C}|}{m!}\ge(1-K/\beta)\theta\ge \theta-K.
\]
The same claim gives $m!|\mathcal{B}|\ge|\mathcal{A}\cap\mathcal{C}||\mathcal{B}|\ge(\beta-K)(m!)^2$, so $|\mathcal{B}|/m!\ge \beta-K\ge \theta-K$.

\smallskip
\noindent\textit{Case 1.} Condition \textup{(i)} holds.
Both $|\mathcal{A}\cap\mathcal{C}|$ and $|\mathcal{B}|$ exceed $2m!/3$. The first part of Lemma \ref{lem:tail} gives $\mathcal{B}\subseteq\mathcal{C}$. Hence $|\mathcal{B}\cap\mathcal{C}|=|\mathcal{B}|>2m!/3$, so the same lemma with the families interchanged gives $\mathcal{A}\subseteq\mathcal{C}$.

\smallskip
\noindent\textit{Case 2.} Condition \textup{(ii)} holds.
We have $m\ge800$ and $|\mathcal{A}\cap\mathcal{C}|,|\mathcal{B}|\ge201(m-1)!$. Lemma \ref{lem:tail} gives $|\mathcal{B}\setminus\mathcal{C}|<m!/m^2$. Since $|\mathcal{B}\cap\mathcal{C}|>(201-1/m)(m-1)!>200(m-1)!$, the same bound holds for $|\mathcal{A}\setminus\mathcal{C}|$.

If either family has a member outside $\mathcal{C}$, the other has at most $2m!/3$ members in $\mathcal{C}$ by Lemma \ref{lem:tail}. Their total sizes are therefore less than $m!+m!/m^2$ and $2m!/3+m!/m^2$, respectively. It follows that
\[
\beta<\frac{(m!+m!/m^2)(2m!/3+m!/m^2)}{(m!)^2}
=\frac23+\frac{5}{3m^2}+\frac1{m^4}
<\frac23+\frac2{m^2}<\frac{23}{25},
\]
where the last two inequalities use $m\ge800$. This contradicts $\beta\ge23/25$, so $\mathcal{A}\cup\mathcal{B}\subseteq\mathcal{C}$.
\end{proof}

We next establish the bounds on $\Phi(v,s)$ needed for the induction.

\begin{lemma}\label{lem:induction}
Let $v\ge2s$ and $s\ge2$ be integers. Then $\Phi(v,s)\le(v/s)^2\Phi(v-1,s-1)$. If $\Phi(v-1,s-1)=1$ and $\Phi(v-1,s)\le \gamma$, then
\begin{equation}\label{eq:recurrence}
\Phi(v,s)\le\max\left\{\frac{(v-1)v^2\gamma}{s(v-s)^3},\ \min\left\{4,\left(1+\frac{(v-1)\gamma}{(v-s)^2}\right)^2\right\}\right\}.
\end{equation}
\end{lemma}

\begin{proof}
Let $\mathcal{F},\mathcal{G}\subseteq S_v$ be nonempty $s$-cross-intersecting families, and let $\beta=|\mathcal{F}||\mathcal{G}|/((v-s)!)^2$. Choose $\sigma\in\mathcal{F}$ and $\tau\in\mathcal{G}$ uniformly and independently. Define the matrices $(a_{ij})$ and $(b_{ij})$ by $a_{ij}=\mathbb{P}(\sigma(i)=j)$ and $b_{ij}=\mathbb{P}(\tau(i)=j)$. By independence, $\mathbb{P}(\sigma(i)=\tau(i))=\sum_j a_{ij}b_{ij}$. Since $\sum_i\mathbb{P}(\sigma(i)=\tau(i))=\mathbb E|\sigma\cap\tau|\ge s$, some index $i$ satisfies $\sum_j a_{ij}b_{ij}\ge s/v$. In row $i$, let $u=\max_j a_{ij}$ and $w=\max_j b_{ij}$. By symmetry assume $u\ge w$. Since $\sum_j a_{ij}=1$, we have $s/v\le\sum_j a_{ij}b_{ij}\le w\le u$.

Choose $j$ and $k$ with $a_{ij}=u$ and $b_{ik}=w$. Restrict $\mathcal{F}$ to permutations mapping $i$ to $j$ and $\mathcal{G}$ to permutations mapping $i$ to $k$. Deleting index $i$ removes at most one agreement. If $j\ne k$, relabel image $j$ as $k$ in the second family, as in the proof of Lemma \ref{lem:structure}. The remaining image sets coincide in either case. Relabelling the remaining indices and images therefore gives two $(s-1)$-cross-intersecting families in $S_{v-1}$ of sizes $u|\mathcal{F}|$ and $w|\mathcal{G}|$. Since $(v-1)-(s-1)=v-s$, the product of their sizes divided by $((v-s)!)^2$ is $\beta uw$. Thus $\beta(s/v)^2\le \beta uw\le \Phi(v-1,s-1)$, proving $\Phi(v,s)\le(v/s)^2\Phi(v-1,s-1)$.

For \eqref{eq:recurrence}, assume $\Phi(v-1,s-1)=1$ and $\Phi(v-1,s)\le \gamma$, so $\beta uw\le1$. Let $\Delta=(v-1)\gamma/(v-s)^2$.

\smallskip
\noindent\textit{Case 1.} $\beta\le(v-1)v^2\gamma/[s(v-s)^3]$.
Then the first term in the maximum in \eqref{eq:recurrence} bounds $\beta$.

\smallskip
\noindent\textit{Case 2.} $\beta>(v-1)v^2\gamma/[s(v-s)^3]$.
Then $\Delta/\beta<(s/v)(1-s/v)$. We show that the second term in \eqref{eq:recurrence} bounds $\beta$.

For each $\ell\ne j$, restrict $\mathcal{F}$ to permutations mapping $i$ to $j$ and $\mathcal{G}$ to permutations mapping $i$ to $\ell$. Since $j\ne\ell$, deleting index $i$ and relabelling preserves all $s$ required agreements. The resulting families in $S_{v-1}$ have sizes $a_{ij}|\mathcal{F}|$ and $b_{i\ell}|\mathcal{G}|$. Hence
\[
\beta(v-s)^2a_{ij}b_{i\ell}
=\frac{(a_{ij}|\mathcal{F}|)(b_{i\ell}|\mathcal{G}|)}{((v-s-1)!)^2}
\le \Phi(v-1,s)\le \gamma.
\]
Summing $a_{ij}b_{i\ell}\le \gamma/[\beta(v-s)^2]$ over $\ell\ne j$ and using $b_{ij}\le w$, we obtain $u(1-w)\le u(1-b_{ij})\le \Delta/\beta$. Since $u\ge s/v$ and $\Delta/\beta<(s/v)(1-s/v)$, this gives $w>1-s/v\ge1/2$.

Now $\beta w^2\le \beta uw\le1$, so $1/2<w\le1/\sqrt \beta$ and $\beta<4$. Since $x(1-x)$ decreases for $x\ge1/2$,
\[
\Delta\ge \beta u(1-w)\ge \beta w(1-w)\ge \beta\,\frac1{\sqrt \beta}\left(1-\frac1{\sqrt \beta}\right)=\sqrt \beta-1.
\]
Thus $\beta\le\min\{4,(1+\Delta)^2\}$, as required.
\end{proof}

We first prove the following containment result for $1\le t\le160$. This supplies the initial cases for the induction in Theorem \ref{thm:cross-product}.

\begin{lemma}\label{lem:small-t}
Let $1\le t\le160$ and $n\ge2t+800$ be integers. If $\mathcal{A},\mathcal{B}\subseteq S_n$ are $t$-cross-intersecting and $|\mathcal{A}||\mathcal{B}|\ge(23/25)((n-t)!)^2$, then $\mathcal{A}\cup\mathcal{B}$ is contained in a $t$-coset.
\end{lemma}

\begin{proof}
Let $\nu_1=402$ and $\nu_s=\nu_{s-1}+h+1$, with $h$ as in Table~\ref{tab:small-t-parameters}, and let $v=\nu_{s-1}$. In each range, $v/s$ decreases with $s$. Hence $v/(v-s)$ increases with $s$ and is largest at the right endpoint.
\begin{table}[htbp]
\centering
\caption{Parameters for the induction in Lemma \ref{lem:small-t}.}\label{tab:small-t-parameters}
\begin{tabular}{cccc}
\toprule
$s$ & $h$ & $v=\nu_{s-1}$ & Maximum of $\xi=v/(v-s)$ \\
\midrule
$2$--$8$    & $18$ & $364+19s$ & $516/508<1.02$ \\
$9$--$35$   & $5$  & $481+6s$  & $691/656<1.06$ \\
$36$--$160$ & $2$  & $589+3s$  & $1069/909<1.20$ \\
\bottomrule
\end{tabular}
\end{table}
Thus $\max\{6s,s+401\}\le \nu_s\le 2s+752$ for $1\le s\le160$. We prove by induction on $s$ that $\Phi(n,s)\le1.1$ for $n\ge \nu_s-1$ and that the claimed containment holds for $n\ge \nu_s$. In the latter range, each pair with product at least $(23/25)((n-s)!)^2$ lies in a common $s$-coset and therefore has product at most $((n-s)!)^2$. Taking both families to be that coset shows that $\Phi(n,s)=1$. Corollary \ref{cor:one} gives the base case $s=1$.

We fix $2\le s\le160$ and assume both assertions at $s-1$.

\Needspace{6\baselineskip}
\begin{claim}\label{claim:initial-range}
For every $n\ge\nu_s-1$, we have $\Phi(n,s)\le1.1$.
\end{claim}
\begin{proof}[Proof of Claim \ref{claim:initial-range}]
The induction hypothesis at $s-1$ gives $\Phi(v-1,s-1)\le1.1$, since $v-1=\nu_{s-1}-1$. Lemma \ref{lem:induction} then gives $\Phi(v,s)\le(v/s)^2\Phi(v-1,s-1)\le1.1(v/s)^2$.

For $v'>v$, the induction hypothesis gives $\Phi(v'-1,s-1)=1$. Let $\xi=v/(v-s)$, $c=\max\{\xi^3/s,24\xi^2/v\}$ and $z=\max\{1.1,c\Phi(v'-1,s)\}$. Since $v'/(v'-s)\le \xi$, the coefficient of $\Phi(v'-1,s)$ in the first term of \eqref{eq:recurrence} is at most $\xi^3/s\le c$. In the second term, $(v'-1)/(v'-s)^2\le \xi^2/v'\le \xi^2/v\le c/24$. Thus the first term is at most $z$, and the second is at most $\min\{4,(1+z/24)^2\}$.

If $z\ge4$, the minimum is at most $4\le z$. If $1.1\le z<4$, then
\[
\frac{(1+z/24)^2}{z}=\frac1z+\frac1{12}+\frac{z}{576}
\le\frac{10}{11}+\frac1{12}+\frac4{576}<1.
\]
Thus both terms in the maximum are at most $z$, and \eqref{eq:recurrence} yields
\begin{equation}\label{eq:linear-rec}
\Phi(v',s)\le\max\{1.1,c\Phi(v'-1,s)\}.
\end{equation}

To prove the first inductive statement, it is enough to show that $\Phi(v+h,s)\le1.1$ by $v+h=\nu_s-1$. If $c<1$, iterating \eqref{eq:linear-rec} $h$ times yields
\[
\Phi(v+h,s)\le\max\{1.1,c^h \Phi(v,s)\}\le\max\{1.1,1.1(v/s)^2c^h\}.
\]
It therefore suffices to show that $(v/s)^2c^h<1$, which also implies $c<1$ since $v>s$.

In each range, $v$ increases and both $v/s$ and $v/s^2$ decrease. 
We use their endpoint values and the bounds on $\xi$ in Table~\ref{tab:small-t-parameters}.

\smallskip
\noindent\textit{Case 1.} $2\le s\le8$.
Here $h=18$, $v/s\le402/2=201$, and $c\le\max\{1.02^3/2,24(1.02)^2/402\}<0.54$. Hence $(v/s)^2c^h<201^2(0.54)^{18}<1$.

\smallskip
\noindent\textit{Case 2.} $9\le s\le35$.
Here $h=5$, $v/s\le535/9<60$, and $c\le\max\{1.06^3/9,24(1.06)^2/535\}<0.14$. Hence $(v/s)^2c^h<60^2(0.14)^5<1$.

\smallskip
\noindent\textit{Case 3.} $36\le s\le160$.
Here $h=2$, so we estimate $(v/s)c$ directly:
\[
\frac vs c=\max\left\{\frac{v}{s^2}\xi^3,\frac{24\xi^2}{s}\right\}
\le\max\left\{\frac{697(1.2)^3}{36^2},\frac{24(1.2)^2}{36}\right\}=0.96.
\]
Thus $(v/s)^2c^h\le0.96^2<1$.

In all three cases, $\Phi(\nu_s-1,s)\le1.1$, and \eqref{eq:linear-rec} preserves this bound for every $n\ge\nu_s-1$.
\end{proof}

It remains to prove containment for $n\ge\nu_s$.
Claim \ref{claim:initial-range} gives $\Phi(n-1,s)\le1.1$ in this range. Since $h\ge2$, we also have $n-3\ge \nu_{s-1}$, so $\Phi(n-3,s-1)=1$ and Lemma \ref{lem:induction} gives $\Phi(n-2,s)\le((n-2)/s)^2$. We can therefore use $G=1.1$ and $H=((n-2)/s)^2$ in Lemma \ref{lem:structure}. Since $n\ge6s$ and $m=n-s\ge401$, we have $s\le m/5$, $n\le6m/5$ and $(n-2)/(m-1)\le6/5$. With these values of $G$ and $H$, formula \eqref{eq:K} gives
\[
K=\frac{1.1s}{m-3}+\frac{s-1}{s}\left(\frac{n-2}{m-1}\right)^2\frac{n-1}{m(m-6)}
\le\frac{1.1m}{5(m-3)}+\frac{(6/5)^3}{m-6}<0.23,
\]
where the last bound follows by taking $m=401$, since both terms decrease with $m$.
Thus $23/25-K>2/3$, and Lemma \ref{lem:structure}(i) with $\theta=23/25$ proves containment. This completes the induction. Since $\nu_t\le2t+752$, the lemma follows.
\end{proof}

\subsection{Proofs of Theorems \ref{thm:cross-product} and \ref{thm:cross-stability}}

\begin{proof}[\textbf{Proof of Theorem \ref{thm:cross-product}}]
It suffices to prove that every $t$-cross-intersecting pair with $|\mathcal{A}||\mathcal{B}|\ge((n-t)!)^2$ is contained in a common $t$-coset. Such a coset has $(n-t)!$ members, so both families must then equal the coset.

Let $N=2t+801$. We prove by induction on $t$ both containment for $n\ge N$ and the auxiliary bound $\Phi(N-1,t)\le1+300/(N-t)$. For $t\le160$, Lemma \ref{lem:small-t} gives containment for $n\ge N-1$, hence both assertions hold. Fix $t\ge161$ and assume both assertions for $t-1$.
\Needspace{6\baselineskip}
\begin{claim}\label{claim:initial-bounds}
$\Phi(N-2,t)\le64$ and $\Phi(N-1,t)\le1+300/(N-t)$.
\end{claim}
\begin{proof}[Proof of Claim \ref{claim:initial-bounds}]
Since $2(t-1)+801=N-2$, the induction hypothesis gives $\Phi(N-2,t-1)=1$ and the auxiliary bound $\Phi(N-3,t-1)\le1+300/m_0$, where $m_0=(N-2)-(t-1)=t+800$. Applying the first inequality of Lemma \ref{lem:induction} at $N-2=2t+799$ yields
\[
\Phi(N-2,t)\le\left(\frac{N-2}{t}\right)^2 \Phi(N-3,t-1)
\le\left(2+\frac{799}{161}\right)^2\left(1+\frac{300}{961}\right)<64.
\]
Together with $\Phi(N-2,t-1)=1$, this permits us to apply \eqref{eq:recurrence} with $v=N-1=t+m_0$, $s=t$ and $\gamma=64$. Since $t/m_0\le1$ and $(1+x)^3\le1+7x$ for $0\le x\le1$, the first term is at most
\[
\frac{64}{t}(1+t/m_0)^3\le64(1/t+7/m_0)\le64(1/161+7/961)<1.
\]
Since $v<2m_0$, the second term is at most $(1+128/m_0)^2\le1+288/m_0\le1+300/(m_0+1)$, using $128/m_0\le1/4$ and $288(m_0+1)\le300m_0$ for $m_0\ge961$. Since $m_0+1=N-t$, the second bound follows.
\end{proof}

We now induct on $n\ge N$ with $t$ fixed. 
We write $m=n-t$, $G=1+300/m$ and $H=64$. Since $m\ge t+801\ge962$, we have $G<1.32$, and \eqref{eq:K} gives
\begin{equation}\label{eq:shared-K}
mK=t+\frac{303t}{m-3}+64\,\frac{t}{m-6}\frac{t-1}{m-1}\frac{n-1}{m-1}
\le t+303+2\cdot64=t+431,
\end{equation}
where $t\le m-6$ and $n-1\le2(m-1)$. Thus $m(1-K)\ge m-t-431\ge370>201$. Lemma \ref{lem:structure}(ii) with $\theta=1$ therefore gives containment at $n$ whenever $\Phi(n-1,t)\le G$ and $\Phi(n-2,t)\le H$.

\smallskip
\noindent\textit{Case 1.} $n=N$.
Claim \ref{claim:initial-bounds} gives $\Phi(N-1,t)\le1+300/(N-t)=G$ and $\Phi(N-2,t)\le64=H$. Hence containment holds at $N$ and $\Phi(N,t)=1$.

\smallskip
\noindent\textit{Case 2.} $n=N+1$.
We have $\Phi(N,t)=1\le G$, while the claim gives $\Phi(N-1,t)\le1+300/(N-t)<64$. Hence containment holds at $N+1$ and $\Phi(N+1,t)=1$.

\smallskip
\noindent\textit{Case 3.} $n\ge N+2$.
Both $n-1$ and $n-2$ lie in the induction range $[N,n-1]$, so $\Phi(n-1,t)=\Phi(n-2,t)=1$ by induction. The same lemma gives containment at $n$.

This proves containment for all $n\ge N$ and, together with the auxiliary bound in Claim \ref{claim:initial-bounds}, completes the induction on $t$.
\end{proof}

\medskip
\begin{proof}[\textbf{Proof of Theorem \ref{thm:cross-stability}}]
Since $n>(48/23)t+800>2t+800$, Lemma \ref{lem:small-t} gives containment for $t\le160$. For $t\ge161$, the proof of Theorem \ref{thm:cross-product} gives $\Phi(n-1,t)\le G=1+300/m$ and $\Phi(n-2,t)\le H=64$, where $m=n-t\ge t+801$. Thus $G<1.32$ and \eqref{eq:shared-K} gives $mK\le t+431$. Since $m>(25/23)t+800$, we have
\[
m\left(\frac{23}{25}-K\right)>(t+736)-(t+431)=305>201.
\]
Applying Lemma \ref{lem:structure}(ii) with $\theta=23/25$, we conclude that both families are contained in a common $t$-coset, as required.
\end{proof}

\section{Proofs of the typical structure theorems}\label{sec:proof-typical-structure}
We first estimate the numbers and sizes of the families used in the counting proofs, together with intersections of distinct $t$-cosets and families $\mathcal{H}(P)$. We then use these estimates to prove the four typical structure theorems.

\subsection{Counting and structural estimates}
The first lemma compares the numbers of partial permutations and maximal $t$-intersecting families with the factorial terms that occur in the size bounds. Its final estimate will be used for both prescribed sizes and random subfamilies.

\begin{lemma}\label{lem:counting-estimates}
Let $t=t(n)$ and $s=s(n)$ be integers satisfying $1\le t\le n-t$, $n-t\ge2$ and $0\le s\le n$. As $n\to\infty$, the following estimates hold:
\[
\log\bigl(\binom ns^2s!\bigr)
=O((n-t)\log(n-t))
=o((n-t-2)!),
\]
and
\begin{equation}\label{p:eq:entropy}
\log M_t(n)\le n2^{2n-2t+1}\log n
=O((n-t)4^{n-t}\log(n-t))
=o((n-t-2)!).
\end{equation}
Moreover,
\begin{equation}\label{p:eq:sparse-growth}
\frac{n2^{2n-2t+1}\log n}
{(n-t)^4\ln\left(\binom n{t+2}^{2}(t+2)!+1\right)}
\longrightarrow\infty.
\end{equation}
\end{lemma}

\begin{proof}
Since $t\le n-t$, we have $n-t\le n\le2(n-t)$. A partial permutation of size $s$ is determined by its domain, its image, and a bijection between them, so there are $\binom ns^2s!$ such partial permutations. Since $\binom ns^2s!=\binom ns(n)_s\le2^n n^n$, we obtain
\[
\log\bigl(\binom ns^2s!\bigr)\le n+n\log n
=O((n-t)\log(n-t)),
\]
with an implied constant independent of $t$ and $s$. Proposition \ref{p:prop:maximal} similarly yields
\[
\log M_t(n)\le n2^{2n-2t+1}\log n
=O((n-t)4^{n-t}\log(n-t)).
\]

It remains to compare these bounds with $(n-t-2)!$. For $n-t\ge4$, at least $\lfloor(n-t-2)/2\rfloor$ factors in this factorial are at least $(n-t-2)/2$, so
\[
\log((n-t-2)!)\ge
\left\lfloor\frac{n-t-2}{2}\right\rfloor
\log\frac{n-t-2}{2}.
\]
On the other hand, $\log((n-t)4^{n-t}\log(n-t))=2(n-t)+O(\log(n-t))$. The difference between the preceding lower bound and this expression tends to infinity. Thus $(n-t)4^{n-t}\log(n-t)=o((n-t-2)!)$, which proves the first two estimates.

Finally, taking $s=t+2$ in the first estimate gives $\ln(\binom n{t+2}^{2}(t+2)!+1)=O((n-t)\log(n-t))$. Since $n\ge n-t$ and $4^{n-t}/(n-t)^4\to\infty$, this proves \eqref{p:eq:sparse-growth}.
\end{proof}

To use Theorem \ref{p:thm:stability}, we next compare the sizes of the families $\mathcal{A}_r$.

\begin{lemma}\label{p:lem:sizes}
Suppose that $1\le t\le n-t$ and $n-t\ge2$. Then $|\mathcal{A}_0|=(n-t)!$ and $|\mathcal{A}_1|=L$. For sufficiently large $n-t$, we have $|\mathcal{A}_r|\le2(n-t)!/3$ for every $2\le r\le\lfloor(n-t)/2\rfloor$. Consequently, $\max_r|\mathcal{A}_r|=\max\{(n-t)!,L\}$ in this range.
\end{lemma}

\begin{proof}
The family $\mathcal{A}_0$ consists of all permutations fixing every index in $[t]$, so $|\mathcal{A}_0|=(n-t)!$. A member of $\mathcal{A}_1$ fixes either all indices in $[t+2]$ or all but one. The first case contributes $(n-t-2)!$ permutations. In the second case, the unique index $i\in[t+2]$ that is not fixed has $t+2$ choices. For each choice, there are $(n-t-1)!$ permutations fixing the other $t+1$ indices, from which we exclude the $(n-t-2)!$ permutations also fixing $i$. Hence
\[
|\mathcal{A}_1|=(n-t-2)!+(t+2)\bigl((n-t-1)!-(n-t-2)!\bigr)=L.
\]

Let $2\le r\le\lfloor(n-t)/2\rfloor$. Choosing $t+r$ fixed indices in $[t+2r]$ and then permuting the remaining indices counts every member of $\mathcal{A}_r$ at least once. Since $t\le n-t$, we obtain
\begin{equation}\label{p:eq:product}
\begin{aligned}
\frac{|\mathcal{A}_r|}{(n-t)!}
\le\binom{t+2r}{r}\frac{(n-t-r)!}{(n-t)!}
=\frac1{r!}\prod_{j=0}^{r-1}\frac{t+2r-j}{n-t-j}
\le\frac1{r!}\prod_{j=0}^{r-1}\left(1+\frac{2r}{n-t-j}\right).
\end{aligned}
\end{equation}
If $r\ge7$, then $n-t-j\ge r+1$ for $0\le j<r$, so each factor in the final product is less than $3$. The sequence $3^r/r!$ decreases for $r\ge7$, since the ratio of successive terms is $3/(r+1)<1$. Thus $|\mathcal{A}_r|/(n-t)!<3^r/r!\le3^7/7!<1/2$. For each $r\in\{2,\ldots,6\}$, the final expression in \eqref{p:eq:product} tends to $1/r!\le1/2$ as $n-t\to\infty$. Together with the case $r\ge7$, this proves the stated bound for sufficiently large $n-t$.
\end{proof}

Combining this comparison with Theorem \ref{p:thm:stability} gives the following bounds for nontrivial families.

\begin{lemma}\label{p:lem:gap}
For sufficiently large $n$ and every integer $1\le t\le n-t$, the following statements hold. If a nontrivial $t$-intersecting family $\mathcal{F}\subseteq S_n$ is not contained in any $\mathcal{H}(P)$, then
\[
|\mathcal{F}|\le\frac23\max\{(n-t)!,L\}.
\]
If $n\ge2t+1$, then $\max_r|\mathcal{A}_r|=(n-t)!$, and every nontrivial $t$-intersecting family satisfies
\[
|\mathcal{F}|\le (n-t)!-(n-t-2)!.
\]
\end{lemma}

\begin{proof}
Since $n-t\ge n/2$, Lemma \ref{p:lem:sizes} implies $\max_r|\mathcal{A}_r|=\max\{(n-t)!,L\}$ for sufficiently large $n$. Suppose that $\mathcal{F}$ is nontrivial and has more than $\frac23\max\{(n-t)!,L\}$ members. Using Theorem \ref{p:thm:stability} with $\eta=e^{-1}-1/3$, we conclude that $\mathcal{F}$ is contained in a double translate of some $\mathcal{A}_r$. The case $r=0$ is excluded because $\mathcal{F}$ is nontrivial. For $r\ge2$, Lemma \ref{p:lem:sizes} would imply $|\mathcal{F}|\le2(n-t)!/3$, a contradiction. Thus $r=1$, contradicting the assumption that $\mathcal{F}$ is not contained in any $\mathcal{H}(P)$. This proves the first statement.

Now suppose that $n\ge2t+1$. The definition of $L$ gives
\[
(n-t)!-L=\bigl((n-2t-1)(n-t-2)+1\bigr)(n-t-2)!\ge(n-t-2)!.
\]
In particular, $L<(n-t)!$, so $\max_r|\mathcal{A}_r|=(n-t)!$. If $\mathcal{F}$ is contained in some $\mathcal{H}(P)$, then $|\mathcal{F}|\le L\le(n-t)!-(n-t-2)!$. If not, the first statement implies $|\mathcal{F}|\le2(n-t)!/3$. This is at most $(n-t)!-(n-t-2)!$ since $n$ is sufficiently large.
\end{proof}

To count subfamilies of the $t$-cosets and of the families $\mathcal{H}(P)$, we need bounds for their intersections. The last bound below will also estimate how many trivial subfamilies a family $\mathcal{H}(P)$ contains.

\begin{lemma}\label{p:lem:overlap}
Suppose that $1\le t\le n-t$ and $n-t\ge5$. Let $P,Q$ be distinct partial permutations of size $t+2$, and let $R,R^{\prime}$ be distinct partial permutations of size $t$. Then
\begin{align}
|S_n[R]\cap S_n[R^{\prime}]|&\le(n-t-1)!,\label{p:eq:coset-overlap}\\
|\mathcal{H}(P)\cap\mathcal{H}(Q)|&\le(n-t-1)!+(t+2)(n-t-2)!\le3(n-t-1)!,\label{p:eq:HH}\\
|\mathcal{H}(P)\cap S_n[R]|&\le2(n-t-1)!.\label{p:eq:HC}
\end{align}
Moreover, distinct partial permutations of size $t$ determine distinct $t$-cosets, distinct partial permutations of size $t+2$ determine distinct families $\mathcal{H}(P)$, and every $\mathcal{H}(P)$ is nontrivial.
\end{lemma}

\begin{proof}
By definition, $S_n[R]\cap S_n[R^{\prime}]=\{\sigma\in S_n:R\cup R^{\prime}\subseteq\sigma\}$. If $R\cup R^{\prime}$ is not a partial permutation, the intersection is empty. Otherwise, $R\ne R^{\prime}$ implies $|R\cup R^{\prime}|\ge t+1$, so the intersection has $(n-|R\cup R^{\prime}|)!\le(n-t-1)!$ members. This proves \eqref{p:eq:coset-overlap}. Since each coset has size $(n-t)!>(n-t-1)!$, distinct partial permutations of size $t$ determine distinct $t$-cosets.

Choose $f\in P\setminus Q$. Every member of $\mathcal{H}(P)\cap\mathcal{H}(Q)$ not containing $f$ must contain $P\setminus\{f\}$, so there are at most $(n-t-1)!$ such permutations. Every member containing $f$ also contains some $t+1$ pairs of $Q$. Since $f\notin Q$, each of the $t+2$ choices of these pairs, together with $f$, prescribes $t+2$ distinct pairs. There are $(n-t-2)!$ extensions if they form a partial permutation, and none otherwise. Summing over the $t+2$ choices counts every member containing $f$ at least once and therefore gives an upper bound. Therefore,
\[
|\mathcal{H}(P)\cap\mathcal{H}(Q)|\le(n-t-1)!+(t+2)(n-t-2)!\le3(n-t-1)!,
\]
where the last inequality follows from $t\le n-t$ and $n-t\ge5$.

To prove \eqref{p:eq:HC}, we distinguish two cases.

\noindent\textit{Case 1.} $R\subseteq P$. A permutation extending $R$ belongs to $\mathcal{H}(P)$ precisely when it contains at least one of the two pairs in $P\setminus R$. For either pair, there are $(n-t-1)!$ permutations containing it together with $R$, while $(n-t-2)!$ permutations contain $R$ and both pairs. Hence $|\mathcal{H}(P)\cap S_n[R]|=2(n-t-1)!-(n-t-2)!$.

\noindent\textit{Case 2.} $R\not\subseteq P$. Choose $f\in R\setminus P$. Every member of the intersection contains $f$ and some $t+1$ pairs of $P$. As in the proof of \eqref{p:eq:HH}, there are at most $(t+2)(n-t-2)!\le2(n-t-1)!$ such permutations. Thus $|\mathcal{H}(P)\cap S_n[R]|\le2(n-t-1)!$ in both cases.

Every $\mathcal{H}(P)$ is a double translate of $\mathcal{A}_1$, so it has size $L$ by Lemma \ref{p:lem:sizes}. Subtracting the first upper bound in \eqref{p:eq:HH} from $L$, we obtain
\[
L-\bigl((n-t-1)!+(t+2)(n-t-2)!\bigr)
=\bigl((t+1)(n-t-3)-1\bigr)(n-t-2)!>0.
\]
Thus $\mathcal{H}(P)\ne\mathcal{H}(Q)$. Finally, $L-2(n-t-1)!=\bigl(t(n-t-2)-1\bigr)(n-t-2)!>0$. By \eqref{p:eq:HC}, no $t$-coset contains $\mathcal{H}(P)$, so $\mathcal{H}(P)$ is nontrivial.
\end{proof}

\subsection{Proofs of Theorems \ref{p:thm:trivial}--\ref{p:thm:nontrivial}}
In the first three proofs, $n\to\infty$ and $1\le t\le(n-1)/2$.

\begin{proof}[\textbf{Proof of Theorem \ref{p:thm:trivial}}]
We estimate the nontrivial and trivial families separately.

\Needspace{6\baselineskip}
\begin{claim}\label{claim:negligible-nontrivial}
We have $I_t^{\nt}(n)=o(2^{(n-t)!})$.
\end{claim}
\begin{proof}[Proof of Claim \ref{claim:negligible-nontrivial}]
Since $S_n$ is finite, every $t$-intersecting family is contained in a maximal one. If a family is nontrivial, any such extension is also nontrivial; otherwise the original family would be contained in a $t$-coset. By Lemma \ref{p:lem:gap}, every nontrivial maximal $t$-intersecting family has at most $(n-t)!-(n-t-2)!$ members. There are at most $M_t(n)$ such maximal families, so counting all their subfamilies gives
\[
I_t^{\nt}(n)\le M_t(n)2^{(n-t)!-(n-t-2)!}.
\]
By \eqref{p:eq:entropy}, we have $\log M_t(n)\le\frac12(n-t-2)!$ for sufficiently large $n$. Consequently,
\[
I_t^{\nt}(n)\le2^{(n-t)!-\frac12(n-t-2)!}.
\]
This proves the claim.
\end{proof}

\Needspace{6\baselineskip}
\begin{claim}\label{claim:trivial-count}
We have $I_t^{\tr}(n)=(\binom nt^{2}t!+o(1))2^{(n-t)!}$. Moreover, only $o(2^{(n-t)!})$ families are contained in more than one $t$-coset.
\end{claim}
\begin{proof}[Proof of Claim \ref{claim:trivial-count}]
There are $\binom nt^{2}t!$ partial permutations of size $t$. By Lemma \ref{p:lem:overlap}, these determine distinct $t$-cosets. Every trivial family is a subfamily of some $t$-coset, and each coset has $2^{(n-t)!}$ subfamilies. For each fixed pair of distinct cosets, \eqref{p:eq:coset-overlap} bounds the number of their common subfamilies by $2^{(n-t-1)!}$. We count the subfamilies of each coset and then subtract, for every pair of distinct cosets, the number of subfamilies contained in both. By Lemma \ref{gen:overlap}, this gives
\[
\binom nt^{2}t!2^{(n-t)!}-\frac12\bigl(\binom nt^{2}t!\bigr)^2 2^{(n-t-1)!}
\le I_t^{\tr}(n)\le \binom nt^{2}t!2^{(n-t)!}.
\]
By Lemma \ref{lem:counting-estimates}, the term subtracted in the lower bound is $o(2^{(n-t)!})$. Consequently,
\[
I_t^{\tr}(n)=\left(\binom nt^{2}t!+o(1)\right)2^{(n-t)!}.
\]
The same estimate shows that only $o(2^{(n-t)!})$ families are contained in more than one $t$-coset.
\end{proof}

Adding the estimates in Claims \ref{claim:negligible-nontrivial} and \ref{claim:trivial-count} proves the counting formula. Since $I_t(n)\ge2^{(n-t)!}$, Claim \ref{claim:negligible-nontrivial} also implies that almost all $t$-intersecting families of permutations in $S_n$ are trivial.
\end{proof}

For families of a prescribed size and for random subfamilies, the size bound in Lemma \ref{p:lem:gap} alone is not sufficient near $n=2t+1$. We therefore use its first assertion to distinguish maximal nontrivial families of size at most $2(n-t)!/3$ from those contained in some $\mathcal{H}(P)$.

\begin{proof}[\textbf{Proof of Theorem \ref{p:thm:fixedsize}}]
A fixed $t$-coset has $(n-t)!$ members, and each of its subfamilies of size $a$ is trivial. Thus there are at least $\binom{(n-t)!}{a}$ trivial families of size $a$. Every nontrivial family is contained in a maximal nontrivial family. By Lemma \ref{p:lem:gap}, each such maximal family either has size at most $2(n-t)!/3$ or is contained in some $\mathcal{H}(P)$. For the first class, Proposition \ref{p:prop:maximal} bounds the number of maximal families by $2^{n2^{2n-2t+1}\log n}$. For the second class, it suffices to count subfamilies of the $\binom n{t+2}^{2}(t+2)!$ families $\mathcal{H}(P)$, each of size at most $(n-t)!-(n-t-2)!$ by Lemma \ref{p:lem:gap}. Counting the subfamilies of size $a$ in both cases gives an upper bound on the number of nontrivial families of size $a$. Dividing this upper bound by $\binom{(n-t)!}{a}$ gives
\[
2^{n2^{2n-2t+1}\log n}
\frac{\binom{\lfloor2(n-t)!/3\rfloor}{a}}{\binom{(n-t)!}{a}}
+\binom n{t+2}^{2}(t+2)!
\frac{\binom{(n-t)!-(n-t-2)!}{a}}{\binom{(n-t)!}{a}}.
\]

For $a\le b\le(n-t)!$, we have
\[
\frac{\binom ba}{\binom{(n-t)!}{a}}
=\prod_{i=0}^{a-1}\frac{b-i}{(n-t)!-i}
\le\left(\frac{b}{(n-t)!}\right)^a.
\]
If $a>b$, the numerator is zero, so the same bound holds. We apply this inequality to both terms. Since $(n-t-2)!/(n-t)!=1/((n-t)(n-t-1))$ and $1-x\le e^{-x}$, the preceding expression is at most
\[
2^{n2^{2n-2t+1}\log n}(2/3)^a
+\binom n{t+2}^{2}(t+2)!
\exp\left(-\frac{a}{(n-t)(n-t-1)}\right).
\]

Since $a\ge n2^{2n-2t+2}\log n$, the first term is at most $2^{(1-2\log(3/2))n2^{2n-2t+1}\log n}$, which tends to zero because $2\log(3/2)>1$. By \eqref{p:eq:sparse-growth}, the natural logarithm of the second term is at most
\[
\ln\left(\binom n{t+2}^{2}(t+2)!\right)
-\frac{n2^{2n-2t+2}\log n}{(n-t)(n-t-1)} \longrightarrow -\infty.
\]
Thus both terms tend to zero uniformly over the stated ranges of $t$ and $a$. Since $\binom{(n-t)!}{a}$ is a lower bound on the number of trivial families, almost all $t$-intersecting families of size $a$ are trivial.
\end{proof}

\begin{proof}[\textbf{Proof of Theorem \ref{p:thm:random}}]
Fix a $t$-coset $\mathcal{C}$, and let $\mu=p(n-t)!$. Then $|\mathcal{C}\cap(S_n)_p|$ has distribution $\operatorname{Bin}((n-t)!,p)$ and mean $\mu$. The hypothesis implies $\mu\ge400n2^{2n-2t+1}\log n$. We compare $\mathcal{C}\cap(S_n)_p$ with the two classes supplied by Lemma \ref{p:lem:gap}.

\Needspace{6\baselineskip}
\begin{claim}\label{claim:random-small}
With high probability, $|\mathcal{F}\cap(S_n)_p|<|\mathcal{C}\cap(S_n)_p|$ for every maximal $t$-intersecting family $\mathcal{F}$ with $|\mathcal{F}|\le2(n-t)!/3$.
\end{claim}
\begin{proof}[Proof of Claim \ref{claim:random-small}]
By the lower tail inequality in Theorem \ref{gen:chernoff}, with $\varepsilon=1/4$,
\[
\mathbb{P}\bigl(|\mathcal{C}\cap(S_n)_p|<3\mu/4\bigr)\le e^{-\mu/32}.
\]

Now let $\mathcal{F}$ be a maximal $t$-intersecting family of size at most $2(n-t)!/3$. For sufficiently large $n$, the number $2(n-t)!/3$ is an integer. The random variable $|\mathcal{F}\cap(S_n)_p|$ has distribution $\operatorname{Bin}(|\mathcal{F}|,p)$. Adding independent Bernoulli trials gives a random variable $Y_0\sim\operatorname{Bin}(2(n-t)!/3,p)$ that is at least $|\mathcal{F}\cap(S_n)_p|$. The mean of $Y_0$ is $2\mu/3$, and $3\mu/4=(1+1/8)(2\mu/3)$. The upper tail inequality in Theorem \ref{gen:chernoff} therefore yields
\[
\mathbb{P}\bigl(|\mathcal{F}\cap(S_n)_p|\ge3\mu/4\bigr)
\le\mathbb{P}(Y_0\ge3\mu/4)
\le\exp\left(-\frac{(1/8)^2(2\mu/3)}{3}\right)
=e^{-\mu/288}.
\]
There are at most $2^{n2^{2n-2t+1}\log n}$ maximal $t$-intersecting families. A union bound shows that, except with probability at most
\[
e^{-\mu/32}+2^{n2^{2n-2t+1}\log n}e^{-\mu/288},
\]
$|\mathcal{C}\cap(S_n)_p|\ge3\mu/4$ and $|\mathcal{F}\cap(S_n)_p|<3\mu/4$ for every maximal family $\mathcal{F}$ of size at most $2(n-t)!/3$. Thus $|\mathcal{F}\cap(S_n)_p|<|\mathcal{C}\cap(S_n)_p|$ for all these families. The displayed error bound tends to zero because $n2^{2n-2t+1}\log n\to\infty$, $\mu\ge400n2^{2n-2t+1}\log n$, and $400/288>\ln2$.
\end{proof}

\Needspace{6\baselineskip}
\begin{claim}\label{claim:random-H}
With high probability, $|\mathcal{H}(P)\cap(S_n)_p|<|\mathcal{C}\cap(S_n)_p|$ for every partial permutation $P$ of size $t+2$.
\end{claim}
\begin{proof}[Proof of Claim \ref{claim:random-H}]
Let $\zeta=p((n-t)!-(n-t-2)!/2)$. By the lower tail inequality in Theorem \ref{gen:chernoff}, with $\varepsilon=1/(2(n-t)(n-t-1))$,
\[
\mathbb{P}\bigl(|\mathcal{C}\cap(S_n)_p|<\zeta\bigr)
\le\exp\left(-\frac{\mu}{8(n-t)^2(n-t-1)^2}\right).
\]
By Lemma \ref{p:lem:gap}, each $\mathcal{H}(P)$ has at most $(n-t)!-(n-t-2)!$ members. As above, adding independent Bernoulli trials gives a random variable $Y_1\sim\operatorname{Bin}((n-t)!-(n-t-2)!,p)$ that is at least $|\mathcal{H}(P)\cap(S_n)_p|$. Since $\zeta=(1+\delta)p((n-t)!-(n-t-2)!)$ for $\delta=1/(2((n-t)(n-t-1)-1))\in(0,1)$, the upper tail inequality in Theorem \ref{gen:chernoff} implies
\[
\begin{aligned}
\mathbb{P}\bigl(|\mathcal{H}(P)\cap(S_n)_p|\ge \zeta\bigr)
&\le\mathbb{P}(Y_1\ge \zeta)\\
&\le\exp\left(-\frac{p((n-t-2)!)^2}{12((n-t)!-(n-t-2)!)}\right)\\
&\le\exp\left(-\frac{\mu}{12(n-t)^2(n-t-1)^2}\right).
\end{aligned}
\]

Taking a union bound over the $\binom n{t+2}^{2}(t+2)!$ families $\mathcal{H}(P)$, we find that, except with probability at most
\[
\left(\binom n{t+2}^{2}(t+2)!+1\right)
\exp\left(-\frac{\mu}{12(n-t)^2(n-t-1)^2}\right),
\]
we have $|\mathcal{H}(P)\cap(S_n)_p|<\zeta\le|\mathcal{C}\cap(S_n)_p|$ for every $P$. By \eqref{p:eq:sparse-growth}, the natural logarithm of this error bound is at most
\[
\ln\left(\binom n{t+2}^{2}(t+2)!+1\right)
-\frac{400n2^{2n-2t+1}\log n}{12(n-t)^2(n-t-1)^2} \longrightarrow -\infty.
\]
Thus the error bound tends to zero uniformly over the stated ranges of $t$ and $p$.
\end{proof}

By a union bound, the conclusions of Claims \ref{claim:random-small} and \ref{claim:random-H} hold simultaneously with high probability. Every nontrivial $t$-intersecting subfamily of $(S_n)_p$ extends to a maximal nontrivial family in $S_n$. By Lemma \ref{p:lem:gap}, that extension either has size at most $2(n-t)!/3$ or is contained in some $\mathcal{H}(P)$. The corresponding claim shows that its intersection with $(S_n)_p$ is smaller than $\mathcal{C}\cap(S_n)_p$. Hence every largest $t$-intersecting subfamily of $(S_n)_p$ is trivial.
\end{proof}

It remains to count nontrivial families when $n\ge2t$ and $n-2t=o(t)$. We first count all subfamilies of the families $\mathcal{H}(P)$, then subtract the trivial ones and bound the number of nontrivial families not contained in any $\mathcal{H}(P)$.

\begin{proof}[\textbf{Proof of Theorem \ref{p:thm:nontrivial}}]
Throughout the proof, $t\to\infty$, $q=o(t)$, and $n-t=t+q$. In particular,
\begin{equation}\label{p:eq:Lratio}
\frac{L}{(n-t)!}
=\frac{t+2}{n-t}-\frac{t+1}{(n-t)(n-t-1)}
\longrightarrow1.
\end{equation}
By Lemma \ref{p:lem:overlap}, there are exactly $\binom n{t+2}^{2}(t+2)!$ distinct families $\mathcal{H}(P)$. Let $J_t(n)$ denote the number of families contained in at least one of them.

\Needspace{6\baselineskip}
\begin{claim}\label{claim:H-count}
We have $J_t(n)=(\binom n{t+2}^{2}(t+2)!+o(1))2^L$. Moreover, only $o(2^L)$ families are contained in two or more distinct families $\mathcal{H}(P)$.
\end{claim}
\begin{proof}[Proof of Claim \ref{claim:H-count}]
Each $\mathcal{H}(P)$ has $2^L$ subfamilies. For each fixed pair of distinct families $\mathcal{H}(P)$ and $\mathcal{H}(Q)$, \eqref{p:eq:HH} bounds the number of their common subfamilies by $2^{3(n-t-1)!}$. By Lemma \ref{gen:overlap}, the difference between the sum of the individual counts and $J_t(n)$ is at most the sum, over distinct pairs $P,Q$, of the numbers of subfamilies contained in both. Hence
\begin{equation}\label{p:eq:alpha}
0\le\binom n{t+2}^{2}(t+2)!2^L-J_t(n)
\le\frac12\left(\binom n{t+2}^{2}(t+2)!\right)^2 2^{3(n-t-1)!}.
\end{equation}
To show that the upper bound in \eqref{p:eq:alpha} is $o(2^L)$, we divide it by $2^L$ and take logarithms. The result is at most
\[
2\log\left(\binom n{t+2}^{2}(t+2)!\right)+3(n-t-1)!-L.
\]
This tends to $-\infty$, since $\log\bigl(\binom n{t+2}^{2}(t+2)!\bigr)=O((n-t)\log(n-t))$ and $L/(n-t)!\to1$. Hence $J_t(n)=(\binom n{t+2}^{2}(t+2)!+o(1))2^L$. The upper bound in \eqref{p:eq:alpha} also bounds the number of families contained in two or more distinct families $\mathcal{H}(P)$, proving the second assertion.
\end{proof}

\Needspace{6\baselineskip}
\begin{claim}\label{claim:H-exceptions}
There are $o(2^L)$ trivial families counted by $J_t(n)$ and $o(2^L)$ nontrivial $t$-intersecting families not contained in any $\mathcal{H}(P)$.
\end{claim}
\begin{proof}[Proof of Claim \ref{claim:H-exceptions}]
We consider the two types of families separately.

\noindent\textit{Case 1.} The family is trivial and is counted by $J_t(n)$. Every trivial family counted by $J_t(n)$ is contained in $\mathcal{H}(P)\cap S_n[R]$ for at least one pair $(P,R)$. By \eqref{p:eq:HC}, the number of such families is at most
\[
\binom n{t+2}^{2}(t+2)!\binom nt^{2}t!2^{2(n-t-1)!}
=o(2^L),
\]
since the logarithm of the product of the two binomial factors and the two factorial factors is $O((n-t)\log(n-t))$, whereas $L/(n-t)!\to1$. This proves the first assertion.

\noindent\textit{Case 2.} The family is nontrivial and is not contained in any $\mathcal{H}(P)$. Extend it to a maximal $t$-intersecting family. This extension is neither trivial nor contained in any $\mathcal{H}(P)$, since either property would also hold for the original family. By Lemma \ref{p:lem:gap}, the extension has size at most $\frac23\max\{(n-t)!,L\}$. Equation \eqref{p:eq:Lratio} implies that, for sufficiently large $t$,
\[
\frac23\max\{(n-t)!,L\}<\frac45L.
\]
Thus the extension has fewer than $4L/5$ members. Consequently, the number of families in this remaining class is at most
\[
M_t(n)2^{4L/5}=o(2^L).
\]
Indeed, \eqref{p:eq:entropy} and \eqref{p:eq:Lratio} imply $\log M_t(n)=o(L)$, so the logarithm of the ratio of this bound to $2^L$ is $-L/5+o(L)\to-\infty$. This proves the second statement.
\end{proof}

By Claim \ref{claim:H-exceptions}, removing the trivial families counted by $J_t(n)$ and adding the nontrivial families contained in none of the families $\mathcal{H}(P)$ changes the count by $o(2^L)$. Claim \ref{claim:H-count} therefore proves the formula for $I_t^{\nt}(n)$. The same two claims show that only $o(2^L)$ nontrivial families are contained in none or in more than one of the families $\mathcal{H}(P)$. Hence almost every nontrivial $t$-intersecting family is contained in a unique $\mathcal{H}(P)$.
\end{proof}

\section{Concluding remarks}
Let $n=2t+q$. For each fixed $0\le c<1/(e-1)$, both conclusions of Theorem \ref{p:thm:nontrivial} remain hold whenever $0\le q\le ct$. Indeed, the identity in \eqref{p:eq:Lratio} gives $L/(n-t)!\ge t/(n-t)\ge1/(1+c)$. 
Choose $b$ with $1-e^{-1}<b<1/(1+c)$. The estimates following \eqref{p:eq:product} give $|\mathcal{A}_r|\le(1/2+o(1))(n-t)!$ uniformly for $r\ge2$. 
Thus, taking $\eta=b-(1-e^{-1})$ in Theorem \ref{p:thm:stability}, we may replace $2/3$ by $b$ in the first statement of Lemma \ref{p:lem:gap}. 
Since $b\max\{(n-t)!,L\}\le b(1+c)L$ and $b(1+c)<1$, the upper bound in Case 2 of the proof of Claim \ref{claim:H-exceptions} becomes $M_t(n)2^{b(1+c)L}=o(2^L)$ by \eqref{p:eq:entropy}. The remaining estimates in Claims \ref{claim:H-count} and \ref{claim:H-exceptions} still hold since $(n-t-1)!=o(L)$.

Conversely, if $q=\lfloor ct\rfloor$ for a fixed $c>1/(e-1)$, the proportion of nontrivial $t$-intersecting families contained in some $\mathcal{H}(P)$ tends to zero. Let $\tau$ be the transposition $(t\;\;t+1)$, and let $\mathcal{E}$ consist of the members of $\mathcal{A}_0$ fixing at least one index outside $[t+1]$. Each member of $\mathcal{E}$ agrees with $\tau$ on $[t-1]$ and at least one further index, so $\mathcal{E}\cup\{\tau\}$ is $t$-intersecting. Moreover,
\[
|\mathcal{E}|=(n-t)!-d_{n-t}-d_{n-t-1}=(1-e^{-1}+o(1))(n-t)!
\quad\text{and}\quad
L=\left(\frac{1}{1+c}+o(1)\right)(n-t)!.
\]
Since $\tau\notin\mathcal{A}_0$, every $t$-coset containing $\tau$ meets $\mathcal{E}$ in at most $(n-t-1)!$ members by \eqref{p:eq:coset-overlap}. Hence at most $\binom nt^2t!\,2^{(n-t-1)!}=o(2^{|\mathcal{E}|})$ of the $2^{|\mathcal{E}|}$ subfamilies of $\mathcal{E}\cup\{\tau\}$ containing $\tau$ are trivial. As $1/(1+c)<1-e^{-1}$, all the families $\mathcal{H}(P)$ together have at most $\binom n{t+2}^2(t+2)!\,2^L=o(2^{|\mathcal{E}|})$ subfamilies. This proves the statement.

We remark that the argument leaves open the case $q=\lfloor t/(e-1)\rfloor$.

\section*{Acknowledgements}
The work of Zixu Li and Jiabao Yang was supported by the National Key R\&D Program of China (Grant No. 2024YFA1013900) 
and the National Natural Science Foundation of China (Grant No. 12471327). 
Jiabao Yang's work was also supported by the China Postdoctoral Science Foundation (Grant No. 2026M793375).
Leilei Zhang's work was supported by the National Natural Science Foundation of China (Grant Nos. 12601664 and 12571365), 
JSPS KAKENHI (Grant No. 25KF0036), the Hubei Provincial Natural Science Foundation of China (Grant No. 2025AFB309), the China Postdoctoral Science Foundation (Grant No. 2025M773113), 
and the Fundamental Research Funds for the Central Universities (Central China Normal University, Grant No. CCNU24XJ026).

\section*{Declarations}
	
\noindent \textbf{Conflict~of~interest}:
The authors declare that they have no known competing financial interests or personal relationships that could have appeared to influence the work reported in this paper.
	
\noindent \textbf{Data~availability}:
Data sharing is not applicable to this paper as no datasets were generated or analyzed during the current study.
	
\noindent \textbf{AI~usage}:
The authors used ChatGPT (GPT-6) to assist in discussing proof strategies, checking proofs, and improving exposition. 
In addition, we used AI tools to simplify and explore possible approaches to all cases of $n$ in the product and stability theorems.
All mathematical arguments and conclusions included in the manuscript were carefully reviewed and independently verified by the authors, who take full responsibility for the content of the work.


\begin{thebibliography}{99}
\small
\bibitem{ALWZ}
R.~Alweiss, S.~Lovett, K.~Wu, J.~Zhang,
\newblock Improved bounds for the sunflower lemma,
\newblock Ann. of Math. (2) \textbf{194} (2021) 795--815.

\bibitem{BDDLS}
J.~Balogh, S.~Das, M.~Delcourt, H.~Liu, M.~Sharifzadeh,
\newblock Intersecting families of discrete structures are typically trivial,
\newblock J. Combin. Theory Ser. A \textbf{132} (2015) 224--245.

\bibitem{CK}
P.~J.~Cameron, C.~Y.~Ku,
\newblock Intersecting families of permutations,
\newblock European J. Combin. \textbf{24} (2003) 881--890.

\bibitem{CDFL}
G.~Chase, N.~Dafni, Y.~Filmus, N.~Lindzey,
\newblock Uniqueness for 2-intersecting families of permutations and perfect matchings,
\newblock Algebr. Comb. \textbf{9} (2) (2026) 357--377.

\bibitem{Ellis}
D.~Ellis,
\newblock Stability for $t$-intersecting families of permutations,
\newblock J. Combin. Theory Ser. A \textbf{118} (2011) 208--227.

\bibitem{EllisCK}
D.~Ellis,
\newblock A proof of the Cameron--Ku conjecture,
\newblock J. Lond. Math. Soc. (2) \textbf{85} (2012) 165--190.

\bibitem{EFP}
D.~Ellis, E.~Friedgut, H.~Pilpel,
\newblock Intersecting families of permutations,
\newblock J. Amer. Math. Soc. \textbf{24} (2011) 649--682.

\bibitem{EL}
D.~Ellis, N.~Lifshitz,
\newblock Approximation by juntas in the symmetric group, and forbidden intersection problems,
\newblock Duke Math. J. \textbf{171} (2022) 1417--1467.

\bibitem{FD}
P.~Frankl, M.~Deza,
\newblock On the maximum number of permutations with given maximal or minimal distance,
\newblock J. Combin. Theory Ser. A \textbf{22} (1977) 352--360.

\bibitem{Hoeffding}
W.~Hoeffding,
\newblock Probability inequalities for sums of bounded random variables,
\newblock J. Amer. Statist. Assoc. \textbf{58} (1963) 13--30.

\bibitem{JLR}
S.~Janson, T.~\L uczak, A.~Ruci\'nski,
\newblock Random Graphs,
\newblock Wiley, 2000.

\bibitem{KKLS}
N.~Keller, A.~Kupavskii, N.~Lifshitz, O.~Sheinfeld,
\newblock A complete intersection theorem for large permutation groups,
\newblock preprint (2026), arXiv:2607.00318v2.

\bibitem{KLMS}
N.~Keller, N.~Lifshitz, D.~Minzer, O.~Sheinfeld,
\newblock On $t$-intersecting families of permutations,
\newblock Adv. Math. \textbf{445} (2024) 109650.

\bibitem{KLS}
N.~Keller, N.~Lifshitz, O.~Sheinfeld,
\newblock The forbidden cross intersection problem for permutations,
\newblock preprint (2025), arXiv:2512.11372.
\bibitem{Kupavskii}
A.~Kupavskii,
\newblock An almost complete $t$-intersection theorem for permutations,
\newblock preprint (2024), arXiv:2405.07843.

\bibitem{KZ}
A.~Kupavskii, D.~Zakharov,
\newblock Spread approximations for forbidden intersections problems,
\newblock Adv. Math. \textbf{445} (2024) 109653.

\bibitem{LM}
B.~Larose, C.~Malvenuto,
\newblock Stable sets of maximal size in Kneser-type graphs,
\newblock European J. Combin. \textbf{25} (2004) 657--673.

\bibitem{MR}
K.~Meagher, A.~S.~Razafimahatratra,
\newblock The Erd\H{o}s--Ko--Rado theorem for 2-pointwise and 2-setwise intersecting permutations,
\newblock Electron. J. Combin. \textbf{28} (4) (2021) Paper No. P4.10.

\bibitem{Saen}
P.~Saengrungkongka,
\newblock Extremal $t$-intersecting families of permutations for large $t$,
\newblock preprint (2026), arXiv:2605.26051.

\bibitem{WL}
J.~Wen, B.~Lv,
\newblock Sharp stability for cross $t$-intersecting families of permutations in the linear range,
\newblock preprint (2026), arXiv:2609.14409v2.

\end{thebibliography}
\end{document}